\documentclass[12pt]{article}
\usepackage[utf8]{inputenc}
\usepackage{authblk}

\usepackage{amsmath,amssymb,amsfonts,graphics,amsthm}
\usepackage{mathabx}
\usepackage{verbatim}
\usepackage{fullpage}
\usepackage{tikz}
\usepackage{graphicx}
\usepackage{amsmath}
\usepackage{amstext}
\usepackage{amsfonts}
\usepackage{amssymb, dsfont}
\usepackage{amsthm}
\usepackage{amsrefs}
\usepackage{mathtools}
\usepackage{color}
\usepackage{graphicx}
\usepackage[colorlinks=true, allcolors=blue]{hyperref}
\usepackage{float}
\allowdisplaybreaks
\usepackage{tikz-cd}
\usepackage{amsbsy}
\usepackage{amscd}
\usetikzlibrary{matrix,arrows,decorations.pathmorphing}
\usepackage{enumitem}
\usepackage{setspace}

\usepackage[english]{babel}

\usepackage[margin=1.0in]{geometry}

\makeatletter
\renewcommand{\and}{\unskip, }
\makeatother

\newtheorem{thm}{Theorem}[section]
\newtheorem{lem}[thm]{Lemma}
\newtheorem{cor}[thm]{Corollary}
\newtheorem{prop}[thm]{Proposition}

\newtheorem{thmx}{Theorem}

\theoremstyle{definition}
\newtheorem{example}[thm]{Example}
\theoremstyle{definition}

\theoremstyle{definition}
\newtheorem{defn}[thm]{Definition}
\theoremstyle{definition}
\newtheorem{remark}[thm]{Remark}

\newcommand{\Prob}{\mathrm{Prob}}
\newcommand{\fO}{\mathcal{O}}

\newcommand{\fH}{\mathcal{H}}

\newcommand{\G}{\mathbb{G}}
\newcommand{\qH}{\mathbb{H}}

\newcommand{\C}{\mathbb{C}}
\newcommand{\N}{\mathbb{N}}
\newcommand{\Z}{\mathbb{Z}}
\newcommand{\R}{\mathbb{R}}
\newcommand{\T}{\mathbb{T}}

\DeclareSymbolFont{lettersA}{U}{txmia}{m}{it}
\DeclareMathSymbol{\W}{\mathord}{lettersA}{151}

\newcommand{\Irrd}{\mathrm{Irr}(\mathbb{\widehat{G}})}

\newcommand{\ad}{\mathrm{ad}}

\newcommand{\Repd}{\mathrm{Rep}(\hat{\mathbb{G}})}
\newcommand{\PF}{\mathrm{PF}}

\newcommand{\mc}[1]{\mathcal{#1}}

\newcommand{\rmv}[1]{}

\newcommand{\F}{\mathbb{F}}

\newcommand{\id}{\text{id}}

\newcommand{\Tr}{\text{Tr}}

\newcommand{\Mor}{\text{Mor}}

\title{Exotic Quantum Group and Quantum Hypergroup C$^\ast$-norms}

\author{Benjamin Anderson-Sackaney\thanks{Department of Mathematics and Statistics, University of Victoria,  Victoria, BC, Canada V8P 5C2, \texttt{bandersonsackaney@uvic.ca}} \and Michael Brannan\thanks{Department of Pure Mathematics and Institute for Quantum Computing, University of Waterloo, 200 University Ave W, Waterloo, ON, Canada N2L 3G1, \texttt{michael.brannan@uwaterloo.ca}} \and Nico Spronk\thanks{Department of Pure Mathematics, University of Waterloo, 200 University Ave W, Waterloo, ON, Canada N2L 3G1, \texttt{nico.spronk@uwaterloo.ca}} \and Matthew Wiersma\thanks{Department of Mathematics and Statistics, University of Winnipeg, 515 Portage Avenue, Winnipeg, MA, Canada R3B 2E9, \texttt{m.wiersma@uwinnipeg.ca}}}

\date{\today}

\begin{document}

\maketitle
\begin{abstract}
    We introduce and study exotic quantum hypergroup $C^*$-algebras associated to the Kac type double coset duals of discrete quantum groups, viewed as discrete quantum hypergroups. Non-amenable examples satisfying a certain integrable Haagerup property are shown to admit a continuum of non-isomorphic exotic quantum hypergroup $C^*$-algebras. We show the double coset spaces associated to quotients of (non Kac type) free unitary compact quantum groups by free orthogonal compact quantum groups are such examples, giving the first non-trivial, non-quantum group examples. For Kac type discrete quantum groups, we introduce spaces of symmetrized $p$-psuedofunctions and relate their enveloping $C^*$-algebras to $\ell^p$-$C^*$-algebras.  We introduce a version of  Powers' averaging property and the unique trace property in this context and show they  are equivalent to the namesake properties of the reduced $C^*$-algebras. We also investigate the local lifting property, local reflexivity using Kirchberg's factorization property, and obtain new examples of exotic tensor product $C^*$-norms.
\end{abstract}

\tableofcontents

\section{Introduction}
Associated to any discrete group $G$ are two canonical $C^*$-algebras that arise as completions of the group algebra $\C[G]$: the reduced $C^*$-algebra $C^*_r(G)\subseteq B(\ell^2(G))$ generated by the left regular representation of $G$, and the universal $C^*$-algebra $C^*(G)$ which encodes all unitary representations of $G$. The reduced and universal $C^*$-algebras of $G$ come with the additional structure of a {\it coproduct} $\Delta$.  If $A$ is either $C^*(G)$ or $C^*_r(G)$, there exists a unique coassociative unital $*$-homomorphism (the coproduct)   $\Delta: A \to A \otimes A$ given by continuously and linearly extending the map $g \mapsto g \otimes g$, for $g \in G$.  The pair $(A,\Delta)$ has the nice property that it completely can be used to recover the group $G$, and it is a {\it compact quantum group (CQG)} in Woronowicz's sense \cite{Wor95}.   We thus call the algebras $C^*_r(G) = C^r(\widehat{G})$ and $C^*(G) = C^u(\widehat{G})$  {\it CQG $C^*$-algebras}. There is always a natural surjective unital $*$-homomorphism $\lambda : C^*(G)\to C^*_r(G)$ extending the idenitity map on $\C[G]$ and intertwining the coproducts.  Moreover, $\lambda$ is injective if and only if $G$ is amenable. When $G$ is non-amenable, there may be non-trivial intermediate CQG $C^*$-algebras $(A,\Delta)$ which factor the canonical quotient map $\lambda$:  
\[
\begin{tikzcd}
C^*(G) \arrow[rr, "\lambda"] \arrow[dr, bend right=15]
  & & C_r^*(G) \\
  & A \arrow[ur, bend right=15] &
\end{tikzcd}.
\]
 Such intermediate $C^*$-algebras $A$ are called {\it exotic CQG $C^*$-algebras}.

By now, we have a systematic way of building exotic CQG $C^*$-algebras of groups. The idea of this approach starts with Brown and Guentner in \cite{BG13}. As a particular case of their approach, they associated to each $\ell^p$-space of $G$ a CQG $C^*$-algebra $C^*_{\ell^p}(G)$ called the {\it $\ell^p$-$C^*$-algebra}.  The basic idea being that $C^*_{\ell^p}(G)$ is normed by the unitary representations $G$ that admit sufficiently many $p$-summable matrix coefficients.   This construction orders the norms accordingly: for $1\leq p\leq q  \le \infty$ there is a canonical quotient map $C^*_{\ell^q}(G)\to C^*_{\ell^p}(G)$.  Moreover, for any $G$ we have $C^*_{\ell^p}(G) = C^*_r(G)$ for $p <\le 2$ and $C^*_{\ell^\infty}(G) = C^*(G)$.  For the free group $\F_N$ on $N\geq 2$ generators, using an $\ell^p$-analogue' of the rapid decay property for free groups, Okayasu showed \cite{Oka14} the canonical quotient map $C^*_{\ell^p}(\F_N)\to C^*_{\ell^q}(\F_N)$ is non-injective whenever $2 \le p < q$. This shows the family $\{C^*_{\ell^p}(\F_N)\}_{2 < p < \infty}$ is a continuum of non-canonically isomorphic exotic CQG $C^*$-algebras.

The above story admits a natural generalization to the setting of {\it discrete quantum groups}. In this work we consider discrete quantum groups as the locally compact quantum groups dual to Woronowicz's compact quantum groups \cite{Wor95, ER94, vD96}. In particular, to each discrete quantum group $\G$
group $\G$ we have two  canonical CQG $C^*$-algebras: the reduced CQG $C^*$-algebra $C^*_r(\G) := C^r(\widehat{\G})\subseteq B(\ell^2(\G))$ defined using the left regular representation of $\G$ and the universal CQG $C^*$-algebra $C^*(\G) := C^u(\widehat{\G})$.  Here $\widehat{\G}$ is the (unique) compact quantum group dual to $\G$.  Each of these CQG C*-algebras arises as a completion of the Hopf *-algebra $\C[\G]:= \mc O(\widehat{\G})$, where $\mc O(\widehat{\G})$ is the span of the matrix coefficients of finite-dimensional unitary representations of $\widehat{\G}$.  As in the classical case, a CQG $C^*$-algebra $A$ is {\it exotic} if the canonical quotient map $
\lambda:C^*(\G) \to C^*_r(\G)$ factors via non-injective canonical quotient maps 
\[
\begin{tikzcd}
C^*(\G) \arrow[rr, "\lambda"] \arrow[dr, bend right=15]
  & & C_r^*(\G) \\
  & A \arrow[ur, bend right=15] &
\end{tikzcd}
\]
intertwining the respective coproducts.

One of the earliest examples of exotic CQG $C^*$-algebras of non-classical discrete quantum groups $\G$ appeared in \cite{KS12} using Kazhdan's property (T), which notably implies the Kac property for $\G$ \cite{Fi10}. Kac type discrete quantum groups $\G$ turn out to be {\it unimodular} - the left and right Haar weights coincide and are tracial, yielding non-commutative $\ell^p$-spaces which turn out to be ideals contained $\ell^\infty(\G)$. This feature allowed Ruan and the second author to define and study $\ell^p$-$C^*$-algebras for Kac type discrete quantum groups in \cite{brannancv}. As in the classical case, an $\ell^p$-$C^*$-algebra $C^*_{\ell^p}(\G)$ is a CQG $C^*$-algebra of $\G$. By formulating an $\ell^p$-variant of the rapid decay property, Ruan and the second author showed that the  family $\{C^*_{\ell^p}(\G)\}_{2< p< \infty}$,  where $\G = \F U_N$ or $\F O_N$ -- the Kac type free unitary and free orthogonal discrete quantum groups --  form a continuum of non isomorphic CQG $C^*$-algebras.

In the non-Kac setting, because the Haar weights are no longer tracial, it is unclear how to construct and define $\ell^p$-$C^*$-algebras for non-unimodular discrete quantum groups. In fact, to our knowledge, there are no good systematic tools for finding lots of exotic CQG $C^*$-algebras for non-amenable,  non-Kac type discrete quantum groups. At this time, we still do not know how to construct many examples, but we make progress in this direction.

Let us now describe the structure of the rest of the paper  and our main results. In  Section \ref{sec: prelims} we present the  preliminaries. 
In Section \ref{sec:cosets}, we take inspiration from recent work of Samei and the  fourth author \cite{SW24}.  Here a general method for proving that the set of $\ell^p$-$C^*$-algebras associated to a discrete group $G$ constains a continuum of non-isomorphic exotic CQG $C^*$-algebras. At the heart of their argument is the following: If a non-amenable group $G$ satisfies an ``$\ell^p$-strengthening'' of the Haagerup property, the {\it integrable Haagerup property (IHAP)}, it can be shown that the function $[1,\infty) \ni p\mapsto \|x\|_{C^*_{\ell^p}(G)}$ is continuous for each $x \in \C[G]$. This observation, when combined with non-amenability of $G$ and the intermediate value theorem, immediately implies that $\{C^*_{\ell^p}(G)\}_{2\leq p < \infty}$ must contain a continuum of non-isomorphic exotic CQG $C^*$-algebras.  It is this ``soft'' approach to exotic CQG C*-algebras that inspires our investigations below.

A quantization of quotients and subgroups to quantum groups comes in the form of coideals (cf. Section \ref{sec:coideals}). It is well known that the idempotent probability measures of a compact group are in bijection with its closed subgroups \cite{KI40}. For a discrete quantum group $\G$, expected coideals of its (compact) dual $\widehat{\G}$ are in bijection with idempotent states on $C^*(\G) = C^u(\widehat{\G})$ (see \cite{SS12, SS17}). In a formal sense, we will say an idempotent state $\omega_\qH$ corresponds to some compact quasi-subgroup $\widehat{\qH}$ of $\widehat{\G}$. Here $\widehat{\qH}$ exists purely as notation, there is, in general, no underlying quantum group associated to $\omega_{\mathbb H}$. The associated Hopf $*$-algebraic/reduced $C^*$-algebraic coideal etc. is denoted by $\C[\qH\backslash\G]$, $C^*_r(\qH\backslash\G)$, etc. Such a notion includes examples where $\omega_\qH$ is factored by the Haar state of some closed quantum subgroup of $\widehat{\G}$, where then $\widehat{\qH}$ denotes this underlying quantum subgroup.

Approximation properties of coideals have rapidly developed lately, motivated by $C^*$-simplicity problems and by being fundamental examples of ergodic coactions (see e.g.,  \cite{And23, AK24, DeR25, KKSV22}). For a classical discrete group $\G = G$ we have that $\qH = G/H$ for some subgroup $H\leq G$. Then $C^*_r(\qH\backslash G) = C^*_r(H)$ is a CQG $C^*$-algebra. A significant challenge moving into the quantum setting is that $C^*_r(\qH\backslash\G)$ is not generally a CQG $C^*$-algebra. However, the double coset algebra $\C[\fH] := \C[\qH\backslash\G]\cap \widehat{R}(\C[\qH\backslash\G])$, always admits a ucp coproduct (cf. Section \ref{sec:double-coset}), making it a compact quantum hypergroup (CQH); see \cite{CV99, DvD11, DVD11b, DeR26, AV25}. We will call the virtual object $\fH$ a {\it double coset dual of $\G$}. Operator algebraic quantum hypergroups have gained prominence both in connection to dynamics and in their own right; see \cite{DeR26, AV25} for developments along these lines.

For a double coset dual $\fH$ of $\G$, there are canonical quotient maps $C^*(\fH)\to A  \to C^*_r(\fH)$ where $A$ is a CQH $C^*$-completion of $\C[\fH]$. We say $A$ is an exotic CQH $C^*$-algebra if the canonical quotient maps are non-injective. In our work, we find the first examples of exotic CQH $C^*$-algebras outside of the setting of discrete quantum groups. It is especially interesting to note that these examples include cases of double coset duals of non-Kac type discrete quantum groups. This is done by considering {\it Kac type} double coset duals $\mc H$.  For these special double coset duals, an analogue of an $\ell^p$-C$^*$-algebra $C^*_{\ell^p}(\mathcal H)$ can be formulated.  If, moreover $\mc H$ satisfies an analogue of the integrable Haagerup property (IHAP), then one can adapt ideas from \cite{SW24} and obtain:
\begin{thmx}[See Theorem~\ref{Exotic CQH Examples}]
 Let $F\in \mathrm{GL}_N(\C)$ be such that $F\overline{F} =\pm 1$ and $N\geq 2$ and consider the double coset duals $\widehat{O^+_F\backslash U^+_F / O^+_F}$ of $\F U_F$. Then $\{C^*_{\ell^p}(\widehat{O^+_F\backslash U^+_F / O^+_F})\}_{2 < p < \infty}$ admits a continuum of exotic CQH $C^*$-algebras.    
\end{thmx}

The above theorem raises the following question, of which a positive answer would yield many new examples of exotic CQG $C^*$-algebras of a non-Kac type discrete quantum group in the cases where $\G = \F U_F$ and $\fH = \widehat{O^+_F\backslash U^+_F / O^+_F}$.
\vspace{.2cm}
~\\
{\bf Problem.} Let $\G$ be a discrete quantum group and $\fH$ a Kac type double coset dual. For every $1\leq p < \infty$, does there exist a CQG $C^*$-algebra $C^*_{p}(\G)$ such that the inclusion map $\C[\fH]\to \C[\G]$ extends to an injective $*$-homomorphism $C^*_{\ell^p}(\fH)\to C^*_p(\G)$?
\vspace{.2cm}

We note that the above problem has an affirmative answer in the case where $\G$ is a Kac type discrete quantum group (Proposition~\ref{Embedding Proposition}): we can simply take $C^*_p(\G) = C^*_{\ell^p}(\G)$.

At least in the Kac case, we have developed a systematic approach for finding exotic CQG $C^*$-algebras via the  $\ell^p$-$C^*$-algebras. Presently, however, these $C^*$-algebras remain poorly understood as operator algebras. We spend Sections \ref{sec:properties1}-\ref{sec:properties2} of this paper studying their properties.

Adapting the work in \cite{SW24} to the setting of Kac type discrete quantum groups, we define the Banach $*$-algebra of symmetrized quantum $p$-pseudofunctions $\PF^*_p(\G)$ and consider their $C^*$-envelopes $C^*_{\PF^*_p}(\G)$ for every $1\leq p < \infty$. As in the classical case, these $C^*$-algebras are intimately related to the $\ell^p$-$C^*$-algebras: for any $2\leq p < \infty$ there exists a canonical quotient map $C^*_{\PF^*_p}(\G)\to C^*_{\ell^p}(\G)$ (Lemma~\ref{PFp to lp Quotients}).  Based on evidence from \cite{SW24} for classical groups, it is natural to conjecture that $C^*_{\PF^*_p}(\G)=  C^*_{\ell^p}(\G)$ for every Kac type discrete quantum group.  We are unable to answer this question at this time, but we do establish this equality for the free orthogonal and free unitary quantum groups in Corollary \ref{cor:equality}, using the rapid decay property and the integrable Haagerup property. For classical discrete groups $G$ we obseerve that $C^*_{\PF^*_p}(G)$ is always at least a CQG $C^*$-algebra (Remark \ref{rem:true for DG}), providing further evidence toward the above conjecture.  One natural advantage of working with the $C^*$-algebras $C^*_{\PF^*_p}(\G)$ over the $\ell^p$-$C^*$-algebras is that the former are amenable to certain interpolation methods.

A discrete quantum group $\G$ is said to be $C^*$-simple if $C^*_r(\G)$ has no non-trivial, proper ideals. This is in stark contrast to $\G$ being amenable, in which case $C^*_r(\G)$ admits a character. The study of $C^*$-simplicity began with Powers in \cite{P75} who introduced a deep combinatorial method, now known as Powers' averaging property, to prove $C^*_r(\F_N)$ is a simple $C^*$-algebra with unique trace. This property was later shown to be equivalent to $C^*$-simplicity independently in \cite{Hag17, Ken20}. 

In \cite{Ban97} Banica showed $C^*_r(\F U_N)$ is simple with a unique trace. Later, Vaes and Vergnioux proved in \cite{VV07} that $C^*_r(\F O_N)$ is also simple with unique trace  by showing convergence of a certain ``quantum conjugation by generators'' map. After that, the second author and Ruan in \cite{brannancv} adapted this method to prove $C^*_{\ell^p}(\F O_N)$ has a unique trace for every $1\leq p < \infty$. An analogue of Powers' averaging property for discrete quantum groups was proposed by the first author and Vergnioux in \cite{AndersonS}. This quantum analogue of Powers' averaging property is implied by the arguments discussed above by Vaes and Vergnioux, the second author and Ruan, and Banica. It remains open to determine if $C^*$-simplicity implies Powers' averaging property for discrete quantum groups.
 In Section~\ref{sec:powers}, we propose an analogue of Powers' averaging property for exotic CQG $C^*$-algebras and prove that, under certain assumptions (which $\ell^p$-$C^*$-algebras satisfy), it is equivalent to Powers' averaging property in the reduced case i.e. in the sense of \cite{AndersonS}. As a consequence, we prove that $C^*_{\ell^p}(\F U_N)$ has a unique trace for all $1\leq p < \infty$, which answers a question left open in \cite{brannancv}. We emphasize that the second and third statements below are new, even in the case where $\G = \F_N$, the free group on $N$ generators
 
\begin{thmx}[See Theorems~\ref{PAP Theorem}, \ref{Characterization of C*simplicity}, \ref{UTPKacDQGs}]
Let $\G$ be a Kac type discrete quantum group and let $\lambda\prec\pi\prec \pi_{\PF^*_p}$.
\begin{enumerate}
    \item $(\G,\lambda)$ has Powers' averaging property if and only if $(\G,\pi)$ has Powers' averaging property.

    \item In particular, if $(\G,\lambda)$ has Powers' averaging property then $C^*_{\pi}(\G)$ admits a unique trace and a unique maximal ideal.

    \item Consequently, if $\G = G$ is a group then $C^*_r(G)$ is simple if and only if $C^*_{\ell^p}(G)$ admits a unique maximal ideal for every $1\leq p < \infty$.

    \item $C^*_r(\G)$ has a unique trace if and only if $C^*_{\ell^p}(\G)$ has a unique trace for every $1\leq p < \infty$.
\end{enumerate}    
\end{thmx}

After these results, we move on in Section~\ref{sec:properties2} to study further properties of the exotic $\ell^p$-$C^*$-algebras of discrete quantum groups that have Kirchberg's factorization property \cite{bhattacharyaw}. We show various properties fail, including the local lifting property, local reflexivity, and the existence of amenable traces (Theorems~\ref{Non LLP},\ref{Non Locally Reflexive},\ref{Non-amenable-trace}). We note that these results apply to the free unitary and free orthogonal discrete quantum groups thanks to \cite{bhattacharyaw}. Then, as a nice application of our methods from this section and the previous ones:
\begin{thmx}[Theorems~\ref{Tensor Product Norms}-\ref{Tensor product corollary}]
Suppose that $\G$ is a non-amenable Kac type discrete quantum group with the IHAP. Then $C^*_r(\G)\otimes_{alg}C^*_r(\G)$ and $C^*_r(\G)\otimes_{alg} C^*(\G)$ each admit $2^{\chi_0}$ many $C^*$-norms.    
\end{thmx}

\noindent{\bf Acknowledgements.} B.A.-S. would like to thank \`Eric Ricard for helpful conversations on noncommutative $L^p$-spaces at a very early stage of this project.  M.B. and M.W. thank the late Zhong-Jin Ruan for helpful input and support at an early stage of this work.  B. A.-S., M.B., N.S. and M.W. were each   supported by NSERC Discovery Grants. \\

\noindent{\bf AI Statement.}  LLMs were not  used by the authors in the research or writing of this manuscript.    

\section{Preliminaries} \label{sec: prelims}

\subsection{Discrete quantum groups}

Let $\G$ be a (von Neumann algebraic) locally compact quantum group (LCQG) given by the tuple $(L^\infty(\G),\Delta, \psi_L,\psi_R)$ with $\sigma$-weakly dense reduced multiplier Hopf $C^*$-algebra $C_0(\G) \subseteq L^\infty(\G)$ in the sense of \cite{KV00, KV00a, Kus01}. Throughout, we will assume $\G$ is a discrete quantum group, however, we will first discuss some preliminaries in the general case. We let $W, V\in B(L^2(\G)\otimes L^2(\G))$ denote the left and right multiplicative unitaries respectively, which satisfy $\Delta(x) = W^*(1\otimes x)W = V(x\otimes 1)V^*$ on $L^\infty(\G)$ and we let $L^2(\G) \cong L^2(L^\infty(\G),\psi_L)$. The left multiplicative unitary associated to the Pontryagin dual LCQG $\widehat{\G}$ is $\widehat{W} = \sigma(W)^*$, where $\sigma : a\otimes b\mapsto b\otimes a$ is the flip map. We will often abandon the hat notation and write $A(\G) := L^1(\widehat{\G})$, $C_0(\widehat{\G}) = C^*_r(\G)$, and $L^\infty(\widehat{\G}) := VN(\G)$. Then $W\in M(C_0(\G)\otimes C^*_r(\G))$, i.e., $C_0(\G) = \{(\id\otimes f)(W) : f\in A(\G)\}^{-\|\cdot\|}$ and $C^*_r(\G) = \{(f\otimes \id)(W) : f\in L^1(\G)\}^{-\|\cdot\|}$. We define convolution on $L^1(\G) := L^\infty(\G)_*$ by $f\star g = (f\otimes g)\circ \Delta$, where $\Delta:L^\infty(\G) \to L^\infty(\G) \overline{\otimes} L^\infty(\G)$ is the comultiplication.

Given an operator $X\in B(H\otimes K)$ on the tensor product of Hilbert spaces $H$ and $K$, we will make use of the leg numbering notation e.g. $X_{23} = 1\otimes X$, $X_{13} = (\sigma\otimes\id)(X_{23})$ etc..

A {\it unitary representation} of $\G$ is a unitary operator $U_\pi \in M(C_0(\G)\otimes \mathcal{K}(H_\pi))$ such that $(\Delta\otimes\id)(U_\pi) = (U_\pi)_{13}(U_{\pi})_{23}$. Then the map $\pi : L^1(\G)\to B(H_\pi)$ given by $\pi(f) = (f \otimes \id)U_\pi$ defines a non-degenerate representation of $L^1(\G)$. We will also interchangably call the pair $(\pi, H_\pi)$ a unitary representation of $\G$, where the associated unitary $U_\pi$ will always be implied. Given unitary representations $(\pi, H_\pi)$ and $(\sigma, H_\sigma)$, we define the tensor product of $\pi\otop \sigma$ by $U_{\pi\otop\sigma} := (U_{\pi})_{12}(U_{\sigma})_{13} \in M(C_0(\G)\otimes \mathcal{K}(H_\pi)\otimes \mathcal{K}(H_\sigma))$ as well as the direct sum $\pi\oplus \sigma$ by $(\pi\oplus \sigma)(f) = \pi(f)\oplus \sigma(f)$ with corresponding unitary representation $U_{\pi\oplus\sigma} = U_\pi \oplus U_\sigma$. We let $C^*_\pi(\G) = \{(f\otimes \id)(U_\pi) : f\in L^1(\G)\}^{-\|\cdot\|}$ and denote $B_\pi(\G) = C^*_\pi(\G)^*$ and $P_\pi(\G) = S(C^*_\pi(\G))$, the state space of $C^*_\pi(\G)$.  

The multiplicative unitary $W$ is a unitary representation of $\G$, which we call the left regular representation of $\G$.  The associated algebra map is denoted $\lambda:L^1(\G) \to B(
L^2(\G))$. We also have that $V$ defines the right regular representation of $\G$ which we denote by $(\rho, \ell^2(\G))$. We write $C^*_r(\G) = C^*_\lambda(\G) = $,  $B_r(\G) = B_\lambda(\G)$,  and $P_r(\G) = P_\lambda(\G)$. There is also a universal representation $U_\varpi$ of $\G$. For this special case, we simply write $C^*_\varpi(\G) = C^*(\G) = C^u_0(\widehat{\G})$, $B_\varpi(\G) = B(\G)$, and $P_\varpi(\G) = P(\G)$.  $P(\G)$ is the quantum group generalization of the compact convex set of normalized positive definite functions on $\G$. By the universal property of $C^*(\G)$, we obtain that unitary representations $U_\pi$ of $\G$ are in bijection with non-degenerate $*$-representations of $C^*(\G)$. Furthermore, we have that $(\id\otimes\pi)(U_\varpi) = U_\pi$, when one regards $U_\varpi$ as an element of $M(C_0(\G) \otimes C^*(\G))$.

For any Hilbert space $H$, we let $\omega_{\xi,\eta}$ denote the normal functional on $B(H)$ given by $\omega_{\xi,\eta}(T) = \langle T\xi,\eta\rangle$. Given a unitary representation $(\pi, H_\pi)$ of $\G$, the coefficient function induced by $\xi,\eta\in H_\pi$ is the operator $\varphi^\pi_{\xi,\eta} = (\id\otimes \omega_{\xi,\eta})(U_\pi) \in M(C_0(\G))$. Then
$$B(\G) \cong \{\varphi^\pi_{\xi,\eta} : \xi,\eta\in H_\pi ~\text{and}~ (\pi, H_\pi) ~ \text{is a unitary representation of $\G$}\}.$$
See \cite{brannanr} for more on coefficient functions for the context of this paper.

From now on, we assume $\G$ is a discrete quantum group (DQG) \cite{vD96}. Then $\widehat{\G}$ is a compact quantum group (CQG) and, in particular, $(C^*_r(\G), \widehat{\Delta})$ is a CQG $C^*$-algebra in the sense of Woronowicz \cite{Wor95} with Haar state $h$. There is a norm dense unital Hopf$^*$-algebra $\mathcal{O}(\widehat{\G}) =: \C[\G]\subseteq L^1(\G)\subseteq C^*_r(\G)$. Then, unitary representations of $\G$ are in one-to-one correspondence with unital $*$-representations of $\C[\G]$ and $C^*_\pi(\G) = \overline{\pi(\C[\G])}$ for any unitary representation $(\pi,H_\pi)$ of $\G$. Finally, given a unitary representation $(\pi_\mu, H_{\pi_\mu})$ induced as the GNS representation of some state $\mu\in P(\G)$ and $a,b\in C^*(\G)$, we let $\omega_{a,b}$ denote the vector functional $\langle(\cdot)\Lambda_\mu(a),\Lambda_\mu(b)\rangle$ where $\Lambda_\mu : C^*(\G)\to H_{\pi_\mu}$ is the GNS map. In particular, $\omega_{1,1}\circ\pi_\mu = \mu$.

It turns out that $C^*(\G)$ is a CQG $C^*$-algebra of $\widehat{\G}$ and we denote its coproduct by $\widehat{\Delta}^u$. Then, by the universal property, there is a unital surjective $*$-homomorphism $\widehat{\Gamma} : C^*(\G)\to C^*_r(\G)$ satisfying the intertwining relation $(\widehat{\Gamma}\otimes \widehat{\Gamma})\circ\widehat{\Delta}^u = \widehat{\Delta}\circ\widehat{\Gamma}$. More generally, for any CQG $C^*$-algebra $(C^*_\pi(\G),\widehat{\Delta}^\pi)$, where $\pi : L^1(\G)\to B(H_\pi)$ is injective, there are canonical unital surjective $*$-homomorphisms $C^*(\G)\to C^*_\pi(\G)\to C^*_r(\G)$ satisfying the above intertwining relation between their respect coproducts. We say $(C^*_\pi(\G),\widehat{\Delta}^\pi)$ is an exotic CQG $C^*$-algebra if the above quotient maps are non-injective.

The set of equivalences classes of finite dimensional unitary representations of $\widehat{\G}$ will be denoted by $\Repd$. The set of equivalence classes of irreducible representations of $\widehat{\G}$ will be denoted $\Irrd$. Every irreducible representation of $\widehat{\G}$ is finite dimensional and every unitary representation decomposes into a direct sum of finite dimensional unitary representations. Then $\Repd$ becomes is a rigid $C^*$-tensor category with tensor product $\otop$ and irreducible objects $\Irrd$ \cite{NT13}. In particular, we can take $W = \oplus_{\pi\in \Irrd}U_\pi$.

There is a multiplier Hopf$^*$-algebra $c_c(\G) = \oplus_{\pi\in \Irrd}B(H_\pi)$ that is norm dense in $c_0(\G) := C_0(\G)$ and weakly dense in $\ell^\infty(\G) := L^\infty(\G) = \prod_{\pi \in \Irrd} B(H_\pi)$. Throughout, we will also denote $\ell^1(\G) := L^1(\G)$ and $\ell^1_c(\G) = \oplus_{\pi\in \Irrd}B(H_\pi)_*\subseteq \ell^1(\G)$. Furthermore, the left and right Haar weights are given by
$$\psi_L(x) = \sum_{\pi\in \Irrd}\Tr(Q_\pi)\Tr(Q_\pi^{-1} xp_\pi) ~ \text{and} ~ \psi_R(x) = \sum_{\pi\in \Irrd}\Tr(Q_\pi)\Tr(Q_\pi xp_\pi)$$
for $x\in c_c(\G)$, where $p_\pi$ is the central support of $B(H_\pi)$ in $\ell^\infty(\G)$ and the element $\delta = (Q_\pi^{-1/2})_{\pi\in \Irrd}$ is the modular operator for $\psi_L$.

We let $(\widehat{\sigma}_t)_{t\in \R}$ and $(\widehat{\tau}_i)_{t\in\R}$ denote the modular automorphism group of the Haar state and scaling automorphism group of $\widehat{\G}$ respectively. We can define extensions $\C\ni z\mapsto \widehat{\tau}_z, \widehat{\sigma}_z$ by $(\widehat{\sigma}_z\otimes\id)(U_\pi) = (1\otimes Q_\pi^{iz})U_\pi(1\otimes Q_\pi^{iz})$ and $(\widehat{\tau}_z\otimes\id)(U_\pi) = (1\otimes Q_\pi^{-iz})U_\pi(1\otimes Q_\pi^{iz})$. Note that $h$ is a KMS state with respect to $\widehat{\sigma}_i$.

\subsection{$D$-representations and CQG $C^*$-algebras}
We will briefly recall here the notion of a $D$-representation of a Kac type discrete quantum group from \cite{brannanr} and mention some key results about them. Since we will soon develop this notion in the more general setting of double coset duals, we will be quite brief.
\begin{defn}
    Let $D\subseteq\ell^\infty(\G)$ be a (not necessarily closed) subspace.
    \begin{enumerate}
        \item  A unitary representation $(\pi, H_\pi)$ is called a {\it $D$-representation} if there exists a dense subpace $H_0\subseteq H_\pi$ such that $\varphi^\pi_{\xi,\eta}\in D$ for all $\xi,\eta\in H_0$.
        
        \item Define the $C^*$-seminorm of $\C[\G]$:
        $$\|a\|_D := \sup\{ \|\pi(a)\| : (\pi,H_\pi) ~\text{is a $D$-representation}\}.$$
        When $\|\cdot\|_D$ is a norm, the resulting $C^*$-algebra $C^*_D(\G) := \overline{\C[\G]}^{\|\cdot\|_D}$ is the $D$-$C^*$-algebra of $\G$.
    \end{enumerate}
\end{defn}
The direct sum of a family of $D$-representations is again a $D$-representation and when $D$ is a subalgebra of $\ell^\infty(\G)$, the tensor product of two $D$-representations is again a $D$-representation. When $c_c(\G)\subseteq D$ then $\lambda$ is a $D$-representation and hence $\|\cdot\|_D$ is a $C^*$-norm on $\C[\G]$.

When we also have that $c_c(\G)\subseteq D$ and $D$ is a subalgebra of $\ell^\infty(\G)$, then $C^*_D(\G)$ has the structure of a CQG $C^*$-algebra of $\widehat{\G}$. We let $\widehat\Delta_D$ denote the associated coproduct. A special case occurs when $D = \ell^p(\G) := L^p(\ell^\infty(\G), \psi)$, the noncommutative (tracial) $L^p$-space of $\ell^\infty(\G)$ for $1\leq p < \infty$. Then we simply write $C^*_{\ell^p}(\G) = C^*_{\ell^p(\G)}(\G)$ and call $C^*_{\ell^p}(\G)$ the $\ell^p$-$C^*$-algebra of $\G$.

For $1\leq p \leq 2$, $C^*_{\ell^p}(\G) = C^*_r(\G)$ and $C^*_{\ell^\infty(\G)}(\G) = C^*(\G)$. More generally, when $1\leq p\leq q < \infty$, the identity map $\C[\G]\to\C[\G]$ extends canonically to surjective, unital $*$-homomorphisms
$$C^*(\G)\to C^*_{\ell^q}(\G)\to C^*_{\ell^p}(\G)\to C^*_r(\G)$$
that intertwine the corresponding coproducts e.g. $(\widehat{\Gamma}\otimes\widehat{\Gamma})\circ\widehat\Delta^u = \widehat\Delta\circ\widehat{\Gamma}$. We say $C^*_{\ell^p}(\G)$ and $C^*_{\ell^q}(\G)$ are {\it canonically isomorphic (or isomorphic as CQG C*-algebras)} if the above surjection $C^*_{\ell^q}(\G)\to C^*_{\ell^p}(\G)$ is injective.

\subsection{Compact quasi-subgroups and coideals}
\label{sec:coideals}
A compact quasi-subgroup $\widehat{\qH}$ of $\widehat{\G}$ is determined by a state $\omega\in P(\G)$ satisfying $\omega\star \omega = \omega$. We call such $\omega$ an {\it idempotent state}. As references, see \cite{SS12, SS17, KK17} and we note that one must be careful about the differences with conventions (e.g., the use of right vs left regular multiplicative unitaries etc). We can then define a completely positive multiplier $L_\omega : \C[\G] \to \C[\G]$ by $L_\omega(a) = (\omega\otimes\id)(\widehat{\Delta}(a))$, which means that $L_\omega$ is a unital completely positive map such that $( L_\omega\otimes\id)\circ\widehat{\Delta} = \widehat{\Delta}\circ L_\omega$. Then the `quotient space'
$$\C[\qH\backslash\G] = \{a\in \C[\G] : L_{\omega}(a) = a\}$$
is a {\it coideal}, i.e., is a unital $*$-subalgebra of $\C[\G]$ such that $\widehat{\Delta}(\C[\qH\backslash\G])\subseteq \C[\qH\backslash\G]\otimes \C[\G]$. To avoid writing down too many `hats', we are writing $\qH\backslash\G$ as the `dual' of $\widehat{\qH}\backslash\widehat{\G}$. This convention is slightly inconsistent with the literature but does not contradict any established notation e.g. see \cite{AK24}. Coideals admit $C^*$-algebraic versions $C^*_r(\qH\backslash\G) := \overline{\C[\qH\backslash\G]}\subseteq C^*_r(\G)$ and $C^*(\qH\backslash\G) := \overline{\C[\qH\backslash\G]}\subseteq C^*(\G)$. The map $L_\omega$ extends continuously to conditional expectations $L_\omega : C^*_r(\G)\to C^*_r(\qH\backslash\G)$ and $L^u_\omega : C^*(\G)\to C^*(\qH\backslash\G)$.

We can define the right version of all objects above: e.g. $R_\omega = (\id\otimes\omega)\circ\widehat{\Delta}$ and correspondingly $\C[\G/\qH]= \{a\in \C[\G] : R_\omega(a) = a\}$. Note that $\omega\circ \widehat{R} = \omega$ and so $L_\omega\circ\widehat{R} = \widehat{R}\circ R_{\omega}$.
\begin{remark}
    If $\G$ is Kac type then every coideal is the `quotient' by some compact quasi-subgroup since the scaling group is trivial, by \cite[Theorem 4.3]{FK18}. This is not the case when $\G$ is not Kac type (e.g. quantum diagonals do not correspond to compact quasi-subgroups when $\G$ is non-Kac type \cite[Proposition 3.5]{FLS16}).
\end{remark}
We say $\omega$ is a {\it Haar idempotent} if $\widehat{\qH}$ is a closed quantum subgroup of $\widehat{\G}$. In this case, $\widehat{\qH}$ is a CQG and there is a surjective unital $*$-homomorphism $q_\qH: C^*(\G)\to C^*(\qH)$ such that $(q_{\qH}\otimes q_{\qH})\circ\widehat{\Delta}^u_\G = \widehat{\Delta}^u_{\qH}\circ q_{\qH}$. Then $\omega= h_{\widehat{\qH}}\circ q_{\qH}$.

The orthogonal projection $P_\omega := (\id\otimes\omega)(W)$ is a group-like projection: it satisfies $(1\otimes P_\omega)\Delta_{\widehat{\G}}(P_\omega) = P_\omega\otimes P_\omega$. Our main references for group-like projections are \cite{FK18, Kas18}. It is invariant with respect to the scaling group, so that $P_\omega\delta = \delta P_\omega$. We also have that $W(P_\omega\otimes 1) = (\id\otimes R_\omega)(W)$ and $(P_\omega\otimes 1)W = (\id\otimes L_\omega)(W)$. We define the (left) quotient space
$$\ell^\infty(\qH) := \{x\in \ell^\infty(\G) : (1\otimes P_\omega)\Delta_\G(x) = x\otimes P_\omega \}$$
which is a von Neumann algebraic coideal, i.e., is a von Neumann subalgebra of $\ell^\infty(\G)$ such that $\Delta(\ell^\infty(\qH))\subseteq \ell^\infty(\G)\otimes \ell^\infty(\qH)$. We have that $P_\omega x= \epsilon(x) P_\omega$ for all $x\in \ell^\infty(\qH)$ and $\epsilon(P_\omega) = 1$. When $\widehat{\qH}$ is a closed quantum subgroup of $\widehat{\G}$, $\ell^\infty(\qH)$ is the LCQG von Neumann algebra of $\qH$ and the coproduct on $\G$ restricts to the coproduct of $\qH$. We can use the identity $W(P_\omega\otimes 1) = (\id\otimes L_\omega)(W)$ to recover $\C[\qH\backslash\G]$ from $P_\omega$:
$$\C[\qH\backslash\G] = \{ (f\otimes\id)(W(P_\omega\otimes 1)) : f\in\ell^1_c(\G) \}.$$

Notions of (co)amenability for coideals were developed in \cite{KKSV22, And23, AK24}. Let $\lambda_\qH : \C[\G]\to B(\ell^2(\qH))$ denote the GNS representation of $\omega$. In the case where $\qH = \{e\}$, i.e. $\omega = \epsilon_{\widehat{\G}}$ is the counit, we recover the usual notion of coamenability of $\widehat{\G}$.
\begin{defn}
    We say $\widehat{\qH}\backslash\widehat{\G}$ is {\it coamenable} if $\lambda_{\qH}$ is weakly contained in $\lambda$. Equivalently, $\omega\in B_r(\G)$.
\end{defn}

\section{$\ell^p$-$C^*$-algebras of Kac type double cosets} \label{sec:cosets}

\subsection{Double cosets and the Kac property}
\label{sec:double-coset}
We will begin by discussing the notion of a double coset by a compact quasi-subgroup and its dual as quantum hypergroups.

We will not describe a general theory of quantum hypergroups but rather we refer the reader to \cite{DvD11} for an algebraic framework and \cite{AV25, CV99} for operator algebraic frameworks. The case of double cosets of quantum groups has long been understood to have the structure of a quantum hypergroup in some sense (e.g. see \cite{Kal01}); for a more recent account, see for example \cite{DVD11b}, and see also \cite{DeR26} for quantum hypergroups induced by ergodic coactions (which includes double cosets as examples).

Let $\G$ be a DQG and let $\widehat{\qH}$ be a compact quasi-subgroup of $\widehat{\G}$ with associated idempotent state $\omega$. In a kind of reverse fashion, we will begin by defining the dual of the associated double coset space and its associated quantum hypergroup structure. The dual of the double coset space is the discrete quantum hypergroup $\fH$ given by $c_c(\fH) := P_\omega c_c(\G) P_\omega$, $c_0(\fH) = P_\omega c_0(\G) P_\omega$, and $\ell^\infty(\fH) = P_\omega \ell^\infty(\G) P_\omega$, where the UCP map
$$\Delta_\fH(x) := (P_\omega\otimes P_\omega)\Delta(x)(P_\omega\otimes P_\omega), ~ x\in \ell^\infty(\fH)$$
is a not necessarily multiplicative coassociative coproduct and its (left) Haar weight is given by $\psi_\fH  = \psi|_{\ell^\infty(\fH)}$. We will also write $\ell^1(\fH) := \ell^\infty(\fH)_* = \{f(P_\omega\cdot P_\omega) : f\in \ell^1(\G)\}$ and $\ell^1_c(\fH) = \ell^1(\fH)\cap \ell^1_c(\G)$.

\begin{defn}
    We will call a discrete quantum hypergroup $\fH$ of the form described above a {\it double coset dual} of $\G$.
\end{defn}
The double coset space is then the compact quantum hypergroup dual $\widehat{\fH} = \widehat{\qH}\backslash\widehat{\G}/\widehat{\qH}$, which is given by
$$\C[\fH] := \fO(\widehat{\fH}) := \C[\qH\setminus \G]\cap \C[\G/\qH]$$
and has a not necessarily multiplicative coassociative UCP coproduct $\Delta_{\widehat{\fH}}(y) = E_{\widehat{\fH}}\circ\widehat{\Delta}(y)$ for $y\in \C[\fH]$, where $E_{\widehat{\fH}} = R_\omega\circ L_\omega = L_\omega\circ R_\omega$. Since $E_{\widehat{\fH}}$ is Haar state preserving, $h|_{\C[\fH]} =: h_{\widehat{\fH}}$ is a Haar state on $\C[\fH]$.
\begin{remark}
\begin{enumerate}
    \item $(\C[\fH], \Delta_{\widehat{\fH}}, \epsilon|_{\C[\fH]} ,h_{\widehat{\fH}})$ is a compact algebraic quantum hypergroup in the sense of \cite{DvD11} and $c_c(\fH) = \widehat{\C[\fH]}$ is its dual.
    \item In the special case where $\omega = \epsilon_{\widehat{\G}}$ is the counit of $\widehat{\G}$, we have that $\qH = \{e\}$ and $\fH = \G$. At the other extreme, when $\omega = h$ then $\qH = \G$ and $\fH = \{e\}$.
\end{enumerate}  
\end{remark}
Let $\lambda_{\fH} : \C[\fH]\to B(\ell^2(\fH))$ be the GNS representation with respect to $h_{\widehat{\fH}}$, which we denote by $(\lambda, \ell^2(\fH))$. Let $C^*_r(\fH) = \overline{\lambda(\C[\fH])}$. Since $h$ is faithful and a KMS state, we easily observe that $\lambda_\fH(a)\mapsto \lambda_\G|_{\C[\fH]}(a)$ is isometric and hence there is a $*$-isomorphism $C^*_r(\fH)\to \overline{\lambda_\G(\C[\fH])}$. We will call $C^*_r(\fH)$ the reduced $C^*$-algebra of $\fH$. We will also define $VN(\fH) = C^*_r(\fH)''$. On $VN(\fH)$ we define the normal coassociative coproduct $\Delta_{\widehat{\fH}} = E_{\widehat{\fH}}\circ\Delta_{\widehat{\G}}$ which weak$^*$ continuously extends the one on $\C[\fH]$. We have that $\Delta_{\widehat{\fH}}$ restricts to a UCP coproduct on $C^*_r(\fH)$. Next, define
$$\|a\|_u := \sup\{ \|\pi(a)\| : \pi : \C[\fH]\to B(H_\pi) ~ \text{is a unital $*$-representation}\}, a\in \C[\fH].$$
\begin{lem}
    We have that $\|\cdot\|_u$ defines a $C^*$-norm on $\C[\fH]$ that is equal to the restriction of the universal norm on $\C[\G]$.
\end{lem}
\begin{proof}
    Since there is a conditional expectation $E_{\widehat{\fH}} : \C[\G]\to \C[\fH]$, every state on $\C[\fH]$ is the restriction of some state on $\C[\G]$. In particular, for any $a\in \C[\fH]$, $\sup_{\varphi\in S(C[\fH])}|\varphi(a)| = \sup_{\varphi\in S(C[\G])}|\varphi(a)|$.
\end{proof}
We will denote $C^*(\fH) = \overline{\C[\fH]}\subseteq C^*(\G)$. Thanks to the above lemma, $C^*(\fH)$ is the universal $C^*$-envelope of $\C[\fH]$. Like in the reduced case, we define the UCP coassociative coproduct $\Delta^u_{\widehat{\fH}} = E_{\widehat{\fH}}\circ\Delta^u_{\widehat{\G}}$. We let $(\varpi, H_\varpi)$ denote the $*$-representation corresponding to the universal completion of $\C[\fH]$.

Finally, the Fourier algebra is $A(\fH) := VN(\fH)_*$, the Fourier-Stieltjes algebras are $B_r(\fH) := C^*_r(\fH)^*$ and $B(\fH) := C^*(\fH)$, and the positive definite functions on $\fH$ are $P(\fH) := S(C^*(\fH))$. Indeed, $B(\fH)$, $B_r(\fH)$, and $A(\fH)$ are all completively contractive Banach algebras with respect to convolution e.g. $\mu\star\nu = (\mu\otimes\nu)\circ\Delta^u_{\widehat{\fH}}$ for $\mu,\nu\in B(\fH)$.

More generally, we let $C^*_\pi(\fH)$ be the $C^*$-algebra generated by a unital $*$-representation $(\pi, H_\pi)$ of $\C[\fH]$, which we will call a {\it unitary representation} of $\fH$. For any unitary representation $(\pi, H_\pi)$, we will abuse notation and write $\pi : C^*(\fH)\to B(H_\pi)$ for the continuous extension of $\pi$ to $C^*(\fH)$. We will say $(\pi, H_\pi)$ is {\it faithful} if $\pi : \C[\fH]\to B(H_\pi)$ is an injective map.

Let $U^\fH_{\varpi_\fH} := (P_\omega\otimes 1)U_\varpi(P_\omega\otimes 1)$, which we note satisfies $\varpi_\fH(f) = \varpi(f) = (f\otimes \id)(U^\fH_{\varpi_\fH})$ for $f\in \ell^1(\fH)$. Then, for any unitary representation $(\pi, H_\pi)$ of $\fH$ we define the representation operator $U^\fH_\pi := (\id\otimes\pi)(U^\fH_{\varpi_\fH})$, which of course, satisfies $\pi(f) = (f\otimes\id)(U^\fH_\pi)$. We also define coefficient functions $\varphi^\pi_{\xi,\eta} = (\id\otimes \omega_{\xi,\eta})(U^\fH_\pi)$ for $\xi,\eta\in H_\pi$. It is worth noting that, despite the terminology, $U^\fH_\pi$ is not generally a unitary operator, however, they can be compressions of unitary representations of $\G$, as we will see in the next paragraph. Note that $\|\pi(f)\|\leq \|\varpi(f)\|\leq \|f\|_1$ for every $f\in \ell^1(\fH)$ and unitary $*$-representation $(\pi,\fH)$ of $\fH$.

Given a unitary representation $(\pi, H_\pi)$ of $\G$, we will let $\pi|_\fH$ denote the restriction to $C^*(\fH)$. Furthermore, for any $f\in\ell^1(\fH)$, $\pi(f) = (f\otimes\id)(U_{\pi}) = (f\otimes\id)((P_\omega\otimes 1)(U_{\pi})(P_\omega\otimes 1))$ so that $U_{\pi|_\fH} = (P_\omega\otimes 1)U_\pi(P_\omega\otimes 1)$.

The $C^*$-algebras $C^*(\fH)$ and $C^*_r(\fH)$ together with their coproducts are examples of CQH $C^*$-algebras of $\fH$ in the following sense.
\begin{defn}
    Let $(\pi, H_\pi)$ be a unitary representation of $\fH$. We say $(C^*_\pi(\fH), \Delta^\pi)$ is a {\it compact quantum hypergroup (CQH)} $C^*$-algebra if $(\pi, H_\pi)$ is faithful (as defined above) and $\Delta^\pi : C^*_\pi(\fH)\to C^*_\pi(\fH)\otimes C^*_\pi(\fH)$ is a completely positive extension of $\Delta_{\widehat{\fH}}$. Often we will simply call $C^*_\pi(\fH)$ a CQH $C^*$-algebra.
\end{defn}

Let $C^*_\pi(\fH)$ be a CQH $C^*$-algebra of $\fH$. It can be checked that the proof of \cite[Theorem 2.3]{CV99} applies to $C^*_\pi(\fH)$, where we note that $\C[\fH]$ is spanned by the positive definite elements in the sense of \cite{CV99}; see also \cite[Section 2.2.2]{AV25}. In particular, the use of the counit in the proof of \cite[Theorem 2.3]{CV99} does not require its continuous extension to $C^*_\pi(\fH)$. The consequence is that there exists a well-defined positive extension $h^\pi_{\widehat{\fH}} : C^*_\pi(\fH)\to \C$ of $h_{\widehat{\fH}}$ which is then the Haar state of $C^*_\pi(\fH)$. Then by taking the GNS representation of $h^\pi_{\widehat{\fH}}$, we obtain a quotient map $\Gamma_\pi : C^*_\pi(\fH) \to C^*_r(\fH)$ which extends the identity map on $\C[\fH]$. By the universal property, $\pi : C^*(\fH)\to C^*_\pi(\fH)$ is a quotient map extending the identity map on $\C[\fH]$. We call these quotient maps the canonical quotient maps. Note that $\lambda_\fH = \Gamma_\pi\circ\pi$.

\begin{defn}
    Let $C^*_\pi(\fH)$ be a CQH $C^*$-algebra of $\fH$. We say $C^*_\pi(\fH)$ is {\it exotic} if the canonical quotient maps $C^*(\fH)\to C^*_\pi(\fH)\to C^*_r(\fH)$ are non-injective.
\end{defn}

Since $(P_\omega\otimes 1)W(P_\omega\otimes 1) = (\id\otimes E_{\widehat{\fH}})(W)$ (see the previous subsection), we have that
\begin{align*}
    \C[\fH] = \{(f\otimes \id)(W) : f\in \ell^1_c(\fH)\} ~\text{and} ~ c_c(\fH) = \{(\id\otimes h(a\cdot))(W) : a\in \C[\fH]\}.
\end{align*}
In fact, the maps $f\mapsto (f\otimes \id)(W)$, $f\in \ell^1(\fH)$ and $f\mapsto (f\otimes\id)(\widehat{W})$, $f\in A(\fH)$ are injective homomorphisms such that we have, as algebras, $c_c(\fH)\subseteq A(\fH)$ and $\C[\fH]\subseteq \ell^1(\fH)$. Furthermore, since $\C[\G] = \mathrm{Span}\ell^1_c(\G)\cap S(\ell^\infty(\G))$, we have that $\C[\fH] = \mathrm{Span}\ell^1_c(\fH)\cap S(\ell^\infty(\fH))$ (see also \cite{AV25,CV99}).
\begin{defn}
    We will say $\widehat{\fH}$ is {\it coamenable} if the counit $\epsilon_{\widehat{\fH}} : \C[\fH]\to \C$ extends continuously as a character to $C^*_r(\fH)\to \C$. Equivalently, $\widehat{\qH}\backslash\widehat{\G}$ is coamenable (cf. \cite[Corollary 6.6]{DeR26}).
\end{defn}
The following proposition appears in \cite{AV25}, however, as is noted in their work, the proof is the same as the quantum group version \cite[Theorem 2.2]{BMT01}.
\begin{prop}\label{Coamenability and Left Regular Representation}
    We have that $\widehat{\fH}$ is coamenable if and only if $\lambda : C^*(\fH)\to C^*_r(\fH)$ is injective.
\end{prop}
We will focus our attention on double cosets with the following property.
\begin{defn}
    We say $\fH$ is {\it Kac type} if the Haar wieght $\psi_\fH$ is tracial. Equivalently, $\delta P_\omega = P_\omega$.
\end{defn}
\begin{lem}\label{Sigma Invariance Implies Kac}
    We have that $\fH$ is Kac type if and only if $\omega\circ \widehat{\sigma}_i = \omega$
\end{lem}
\begin{proof}
    Let $\pi\in \Repd$. Since $\delta P_\omega = P_\omega \delta$, it follows that  $Q_\pi^{-2}P_\omega= Q_\pi^{-1}P_\omega Q_\pi^{-1} = (\omega\otimes\id)((\widehat{\sigma_{i}}\otimes\id)(U_\pi))$. Then, clearly $\omega \circ\widehat{\sigma}_i = \omega$ if and only if $Q_\pi^{-2} P_\omega = P_\omega$ for all $\pi\in\Repd$. The result follows easily from here.
\end{proof}
Consider the case where $\widehat{\qH}$ is a closed quantum subgroup of $\widehat{\G}$. Recall $\omega = h_{\widehat{\qH}}\circ\pi_{\widehat{\qH}}$ where $q_{\qH} : C^*(\G)\to C^*(\qH)$ is the associated morphism. The following gives a connection between Kac type double cosets induced by a closed quantum subgroup and states on $C^*(\G)$ that are KMS with respect to the modular automorphism of the Haar state.
\begin{thm}\label{Kac type quotients and KMS states}
    The following are equivalent for a double coset dual $\fH$ of a discrete quantum group $\G$:
    \begin{enumerate}
        \item $\fH$ is Kac type and $\widehat{\qH}$ is a closed quantum subgroup of $\widehat{\G}$;
        \item $\widehat{\qH}$ is a closed quantum subgroup of $\widehat{\G}$ and $q_{\qH}\circ \widehat{\sigma}_i^\G = \widehat{\sigma}^{\qH}_i\circ q_{\qH}$;
        \item $\omega$ is a KMS state with respect to $\widehat{\sigma}_i$.
    \end{enumerate}
\end{thm}
\begin{proof}
    $(2\iff 3)$: Note that if $\omega$ is a KMS state then it follows from a routine Cauchy-Schwarz argument that $\{a\in C^*(\G) : \omega(a^*a) = 0\}$ is an ideal in $C^*(\G)$. By \cite[Theorem 3.3]{FST13} $\omega$ is a Haar type idempotent state, i.e., $\widehat{\qH}$ is a closed quantum subgroup of $\widehat{\G}$. Next, if $\widehat{\qH}$ is a closed quantum subgroup of $\widehat{\G}$ then it is straightforward to check that $\omega$ is KMS with respect to $\widehat{\sigma}_i$ if and only if $q_{\qH}\circ \widehat{\sigma}^\G_i = \widehat{\sigma}^{\qH}_i\circ q_{\qH}$.

    $(1\iff 3)$: Suppose $\fH$ is Kac type and $\widehat{\qH}$ is a closed quantum subgroup of $\widehat{\G}$. First, we will adapt the argument in \cite[Appendix]{McCarthy23} to prove that $\delta$ is an (unbounded) positive invertible operator on $\ell^2(\qH)$. From this it follows that $\delta = \delta_{\qH}$ is the modular operator for the Haar weight on $\ell^\infty(\qH)$. Hence, for any $\pi\in \Repd$,
    $$(q_{\qH}\circ\widehat{\sigma}^\G_i\otimes\id)(U_\pi) = (1\otimes \delta^{1/2})(q_{\qH}\otimes\id)(U_\pi)(1\otimes \delta^{1/2}) = (\widehat{\sigma}^{\qH}_i\circ q_{\qH}\otimes\id)(U_\pi).$$

    To prove that $\delta$ defines an operator on $\ell^2(\qH)$, we will show that  $p_\pi \delta Z = Z p_\sigma \delta$ for all $\pi,\sigma\in \Irrd$ and
    $$Z\in \mathrm{Mor}_{\widehat{\qH}}(\pi|_{\widehat{\qH}},\sigma|_{\widehat{\qH}}) = \{ X\in B(H_\pi,H_\sigma) : (X\otimes 1)U_{\pi|_{\widehat{\qH}}} = U_{\sigma|_{\widehat{\qH}}}(X\otimes 1)\}$$ 
    where $U_{\pi|_{\widehat{\qH}}} := (q_{\qH}\otimes\id)(U_\pi)$ and $p_\pi : \ell^2(\G)\to H_\pi$ is the minimal central projection corresponding to $\pi$ (see the proof of \cite[Proposition 6.6]{McCarthy23}). Indeed, this shows that the matrix blocks of $\delta$ belong $\ell^\infty(\qH)$ and hence $\delta$ canonically identifies as an operator on $\ell^2(\qH)$. Accordingly, observe that since $\delta P_\omega = P_\omega$, $\delta\otimes P_\omega = \Delta(\delta)(1\otimes P_\omega)$. Then, if we take $X\in \Mor_{\widehat{\G}}(\rho, \pi\otop \sigma)$ and $Y\in \Mor_{\widehat{\qH}}(\epsilon, \sigma|_{\widehat{\qH}})$,
    $$\delta p_\rho X^*(1\otimes Y) = X^*(p_{\pi}\otimes p_{\sigma})\Delta(\delta)(1\otimes Y) = X^*(p_{\pi}\otimes p_{\sigma})(\delta\otimes 1)Y = X^*(1\otimes Y)p_\pi \delta$$
    for any $\pi,\sigma, \rho\in \Repd$, where we have used the fact that $\epsilon(P_\omega) = 1$. As shown in the proof of \cite[Proposition 6.6]{McCarthy23}, it suffices to consider $Z\in \mathrm{Mor}_{\widehat{\qH}}(\pi|_{\widehat{\qH}},\sigma|_{\widehat{\qH}})$ in the form $X^*(1\otimes Y)$ above, thus completing the proof.
    
    Conversely, it follows immediately from Lemma~\ref{Sigma Invariance Implies Kac} that if $\omega$ is KMS with respect to $\widehat{\sigma}_i$ then $\fH$ is Kac type. The fact that $\widehat{\qH}$ is a closed quantum subgroup of $\widehat{\G}$ follows from the same argument as at the start of the proof.
\end{proof}
A complementary result can be gleaned from \cite{And24}, using \cite[Lemma 5.2]{KKSV22}: $\omega$ is KMS with respect to $\widehat{\tau}_i$ if and only if $\widehat{\qH}$ is Kac type. This generalizes the fact that the Haar state of a CQG $\widehat{\G}$ is KMS with respect to $\widehat{\tau}_i$ if and only if $\widehat{\G}$ is Kac type.
\begin{cor}\label{Kac Type Characterization}
    Let $\widehat{\qH}$ be a closed quantum subgroup of $\widehat{\G}$. The asscociated idempotent state $\omega$ is KMS with respect to both $\widehat{\sigma}_i$ and $\widehat{\tau}_i$ if and only if $\G$ is Kac type. In particular, $\G$ is Kac type if and only if both $\mathcal{H}$ and $\qH$ are Kac type.
\end{cor}
\begin{proof}
    If $\G$ is Kac type then $\qH$ is Kac type and $\widehat{\sigma}_i = \id = \widehat{\tau}_i$, which means that the KMS property is just the tracial property. The proof is complete upon observing that $\omega = \pi_{\widehat{\qH}}\circ q_\qH$ is a tracial state. Conversely, suppose that $\omega$ is KMS with respect to both $\widehat{\sigma}_i$ and $\widehat{\tau}_i$. According to the combination of Theorem~\ref{Kac type quotients and KMS states} and the paragraph above this corollary, $q_{\qH}\circ\widehat{\sigma}^\G_i = \widehat{\sigma}_i^{\qH}\circ q_{\qH} = q_{\qH}$. Fix $\pi\in \Repd$ and let $(q_{\qH}\otimes\id)(U_\pi) = V\in \mathrm{Rep}(\widehat{\qH})$. Then, an application of $\epsilon_{\widehat{\qH}}\otimes\id$ to the equation $V = (1\otimes Q^{-1}_\pi)(V) (1\otimes Q^{-1}_\pi)$ shows $Q^{-2}_\pi = 1$. Since $Q_\pi$ is positive, $Q_\pi = 1$, and thus $\G$ is Kac type. The claim that $\G$ is Kac type if and only if both $\mathcal{H}$ and $\qH$ are Kac type follows from Theorem~\ref{Kac type quotients and KMS states}.
\end{proof}

\subsection{$\ell^p(\fH)$-representations of Kac type double cosets}

We will begin with the definition of a $D$-$C^*$-algebra for a double coset space $\fH$.
\begin{defn}
    Let $D\subseteq \ell^\infty(\fH)$ be a subspace. A {\it $D$-representation} of $\fH$ is a unitary representation $(\pi, H_\pi)$ of $\fH$ such that there exists a dense subspace $H_0\subseteq H_\pi$ such that for all $\xi,\eta\in H_0$, $\varphi^{\pi}_{\xi,\eta}\in D$. The {\it $D$-$C^*$-algebra} of $\fH$ is the $C^*$-algebra $C^*_D(\fH)$ generated by $\C[\fH]$ and the semi-norm $\|a\|_D = \sup\{ \|\pi(a)\| : (\pi, H_\pi) ~ \text{is a $D$-representation of $\fH$}\}$, $a\in \C[\fH]$.
\end{defn}
We summarize the basic properties of $D$-representations that readily generalize from quantum groups to quantum hypergroups.
\begin{prop}
    \begin{enumerate}
        \item Every $D$-$C^*$-algebra $C^*_D(\fH)$ admits a faithful unital $*$-representation $\pi_D : C^*_D(\fH)\to B(H_D)$ that is a $D$-representation of $\fH$.
        
        \item If $c_c(\fH)\subseteq D\subseteq\ell^\infty(\fH)$ is a subalgebra then $C^*_D(\fH)$ is a CQH $C^*$-algebra.

        \item If $D_1\subseteq D_2 \subseteq\ell^\infty(\fH)$ are subspaces then the identity map on $\C[\fH]$ extends to a surjective unital $*$-homomorphism $C^*_{D_2}(\fH)\to C^*_{D_1}(\fH)$.
    \end{enumerate}
\end{prop}
\begin{proof}
    \begin{enumerate}
        \item The proof follows similarly to the proof of \cite[Proposition 3.12 (1)]{brannancv}: observe that $(\pi_D, H_D)$ is obtained as the universal $D$-representation of $\fH$.
        
        \item First note that the condition $c_c(\fH)\subseteq D$ can be used to show that $\lambda$ is a $D$-representation and hence $\|\cdot\|_D$ is a norm on $\C[\fH]$, meaning that there is a canonical inclusion $\C[\fH]\subseteq C^*_D(\fH)$ (see \cite[Proposition 3.7]{brannancv}).
        
        Write $B_D(\fH) = C^*_D(\fH)^*$ and let $(\pi_i, H_{\pi_i})$ be $D$-representations of $\fH$ for $i = 1,2$. Let $H^i_0\subseteq H_{\pi_i}$ be a dense subspace such that $\varphi^{\pi_i}_{\xi_i,\eta_i}\in D$ for all $\xi_i,\eta_i\in H^i_0$. Then $\varphi^{\pi_1}_{\xi_1,\eta_1}\varphi^{\pi_2}_{\xi_2,\eta_2}\in D$ for all $\xi_1,\eta_1\in H^1_0, \xi_2,\eta_2\in H^2_0$. We can observe as in \cite[Section 3.4]{brannancv} that $B_D(\fH)$ identifies with the weak$^*$ closure of the set of all coefficient functions of all $D$-representations of $\fH$. Hence, $B_D(\fH)\subseteq B(\fH)$ is a weak$^*$ closed subalgebra. Let $\pi_D : C^*(\fH)\to C^*_D(\fH)$ be a continuous extension of $\pi_D$ from part $1$. The adjoint $\pi_D^* : B_D(\fH)\to B(\fH)$ is the canonical embedding of $B_D(\fH)$ into $B(\fH)$. In particular, $\pi_D^*(\mu)\star \pi_D^*(\varphi)\in B_D(\fH)$ for all $\mu, \varphi\in B_D(\fH)$. Hence the map $\Delta^D : C^*_D(\fH)\to C^*_D(\fH)\otimes C^*_D(\fH)$ defined by setting $(\varphi\otimes\mu)(\Delta^D(\pi_D(a))) := ((\varphi\circ\pi_D)\otimes (\mu\circ\pi_D))(\Delta^u(a))$ for $\varphi,\mu\in B_D(\fH)$ is a well-defined UCP map. It is straightforward to check additionally that $\Delta^D$ is coassociative, as desired.
        
        \item Follows similarly to the proof of \cite[Proposition 3.12 (3)]{brannancv}.
    \end{enumerate}    
\end{proof}
From now on we will only consider the special case where $\fH$ is Kac type. Then $\psi_\fH$ is a tracial weight. For $1\leq p < \infty$ we let
$$\ell^p(\fH) := L^p(\ell^\infty(\fH), \psi_\fH) = \{x\in \ell^\infty(\fH) : \psi_\fH(|x|^p) < \infty\}.$$
In particular, we will be able to apply a noncommutative analogue of H\"older's inequality and make use of the contractive containment $\ell^p(\fH)\subseteq \ell^q(\fH)~ \text{if}~ p\leq q$. We will write $\|x\|_{\fH,p} = \psi_\fH(|x|^p)^{1/p}$. Note that when $\G$ is Kac type,
$$\|P_\omega x P_\omega\|^p_{\G,p} = |\psi_\G(|P_\omega x P_\omega |^p)| = |\psi_\fH(|P_\omega x P_\omega|^p)| = \|P_\omega x P_\omega \|^p_{\fH,p}.$$
In the special case where $p =1$, we have the canonical isometric isomorphism $\ell^1(\fH)\cong \ell^\infty(\fH)_*$, $f\mapsto x_f$, where $f = \psi_\fH(x_f\cdot) = \psi_L^\G(x_f\cdot)$. Then, for $f\in\ell^1(\G)$, $f(P_\omega\cdot P_\omega) = \psi^\G_L(P_\omega x_f P_\omega\cdot)$ which shows that $\ell^1(\fH) = P_\omega \ell^1(\G) P_\omega\subseteq \ell^\infty(\G)$. Furthermore, the map
$$\ell^1(\G)\ni x\mapsto P_\omega x P_\omega \in \ell^1(\fH)$$
is a contractive projection.

Define the $\ell^p(\fH)$-$C^*$-algebra $C^*_{\ell^p}(\fH) := C^*_{\ell^p(\fH)}(\fH)$ and set $B_{\ell^p}(\fH) = C^*_{\ell^p}(\fH)^*$ and $P_{\ell^p}(\fH) = S(C^*_{\ell^p}(\fH))$. We also have that $B_{\ell^\infty}(\fH) = C^*(\fH)^*$. Since $\ell^p(\fH)\subseteq \ell^\infty(\fH)$ is a subalgebra, $C^*_{\ell^p}(\fH)$ is a CQH $C^*$-algebra for any $1\leq p < \infty$.

Just like in \cite{brannanr}, we can prove that the action of $\ell^1(\fH)$ on itself is `compatible' with the action of $\ell^1(\fH)$ on $\ell^\infty(\fH)$. More precisely, by the same proof of \cite[Lemma 4.3]{brannanr} we have that
$$\psi_\fH((f\otimes \id)\Delta_\fH(x)(\cdot)) = \psi_\fH(x(\cdot))\star (f\circ S), f\in \ell^1(\fH), x\in \ell^\infty(\fH)$$
and
$$\psi_\fH((\id\otimes f)\Delta_\fH(x)(\cdot)) = (f\circ S)\star \psi_\fH(x(\cdot)), f\in \ell^1(\fH), x\in \ell^\infty(\fH),$$
where $S$ denotes the antipode of $\G$.
In particular, by using the same interpolation argument (we leave the details of interpolation to be read in \cite{brannanr}) we obtain both a left and a right action of $\ell^1(\fH)$ on $\ell^p(\fH)$.
\begin{lem}\label{Extending Lp Representations}
    The GNS representation $(\pi_\varphi, H_{\pi_\varphi})$ of $\varphi\in \ell^p(\fH)\cap P(\fH)$ on $C^*(\fH)$ is an $\ell^p(\fH)$-representation of $\fH$.
\end{lem}
\begin{proof}
    Fix $a,b\in \C[\fH]$ and let $(f_a\otimes \id)(W_\G) = a$ and $(f_{b^*}\otimes\id)(W_\G) = b^*$ where $f_a, f_{b^*}\in \ell^1_c(\fH)$. Then, using the observation in the paragraph above the statement of this lemma,
    \begin{align*}
        \varphi^{\pi_\varphi}_{a,b} &= ((f_{b^*}\otimes\id\otimes f_{a})\circ(\Delta_\fH\otimes \id)\circ\Delta_\fH)\otimes \omega_{1,1})((\id\otimes\pi)(W_\G))
        \\
        &= (f_{b^*}\otimes\id\otimes f_{a})\circ(\Delta_\fH\otimes \id)\circ\Delta_\fH(\varphi)\in \ell^p(\fH).
    \end{align*}
    Since $\C[\fH]$ is a dense subspace of $H_{\pi_\varphi}$, we have that $\pi_\varphi$ is an $\ell^p(\fH)$-representation.
\end{proof}
With Lemma~\ref{Extending Lp Representations} in hand, it follows from the same proof as \cite[Proposition 4.3]{wiersma15b} that
$$B_{\ell^p}(\fH) = \overline{\mathrm{Span}\ell^p(\fH)\cap P(\fH)}^{wk^*}.$$
We can use this and Lemma~\ref{Extending Lp Representations} to prove that the representation induced by the norm $\|a\| = \sup\{\|\pi_\varphi(a)\| : \varphi\in \ell^p(\fH)\cap P(\fH)\}$ is a faithful $\ell^p(\fH)$-representation of $C^*_{\ell^p}(\fH)$.

\begin{thm}\label{Lp Reps of H}
The following hold:
\begin{enumerate}
    \item If $1\leq p\leq q < \infty$ then the identity map on $\C[\fH]$ extends to a surjective $*$-homomorphism $C^*_{\ell^q}(\fH)\to C^*_{\ell^p}(\fH)$.
    
    \item The canonical quotient map $C^*(\fH)\to C^*_{\ell^p}(\fH)$ is injective for some $1\leq p < \infty$ if and only if $\widehat{\fH}$ is coamenable.

    \item We have that $C^*_{\ell^p}(\fH) = C^*_r(\fH)$ if $1\leq p \leq 2$.
\end{enumerate}
\end{thm}
\begin{proof}
\begin{enumerate}
    \item This follows similarly to the proof of \cite[Proposition 3.12]{brannanr}: all that is required for the proof is the containment $\ell^p(\fH)\subseteq \ell^q(\fH)$.

    \item The proof is an adaptation of the proof of \cite[Theorem 4.5]{brannanr} where minor adjustments have to be made. If $\fH$ is coamenable, then the canonical quotient map $C^*(\fH) \to C^*_r(\fH)$ is injective by Proposition~\ref{Coamenability and Left Regular Representation}. Since the canonical quotient maps $C^*(\fH)\to C^*_{\ell^p}(\fH)\to C^*_r(\fH)$ factor $C^*(\fH) \to C^*_r(\fH)$ above for all $1\leq p < \infty$, they all must be injective too.

    Conversely, suppose that the canonical quotient map $C^*(\fH)\to C^*_{\ell^p}(\fH)$ is injective for some $1\leq p < \infty$. Let $k\geq p$ be a positive integer. Then the canonical quotient map $C^*(\fH)\to C^*_{\ell^k}(\fH)$ is injective and the counit $\widehat\epsilon_\fH := \widehat\epsilon|_{\C[\fH]} : \C[\fH] \to\C$ admits a continuous extension $\widehat\epsilon^k_{\fH} : C^*_{\ell^k}(\fH)\to \C$. By a similar argument as in the proof of \cite[Proposition 3.12]{brannanr}, we can assume that $C^*_{\ell^k}(\fH)\cap \mathcal{K}(\fH_k) \neq \varnothing$ where we have chosen a faithful $\ell^k$-representation $\pi_k : C^*_{\ell^k}(\fH)\to B(H_k)$.

    By Glimm's lemma \cite[Lemma II.5.1]{Dav96}, there exists a net of unit vectors $(\xi_i)\subseteq H_k$ such that $\widehat\epsilon^k_\fH = \lim\omega_{\xi_i,\xi_i}$ (weakly). In particular, for any $f\in \ell^1(\fH)$,
    $$f(1) = \lim_i(f\otimes \omega_{\xi_i,\xi_i})(U^\fH_{\pi_k}) = \lim_i\langle f, \varphi^{\pi_k}_{\xi_i,\xi_i}\rangle.$$
    This shows $\varphi^{\pi_k}_{\xi_i,\xi_i}\to^{wk^*} 1$ in $\ell^\infty(\fH)$. Since $(\pi_k, H_k)$ is an $\ell^k$-representation, we can assume further that each $\xi_i$ belongs to the associated dense subspace $H_0\subseteq H_k$ such that $\varphi^{\pi_k}_{\xi_i,\xi_i}\in \ell^k(\fH)\cap P(\fH) \subseteq P_{\ell^k}(\fH)$ for all $i$. By H\"older's inequality and since the convolution of two states on $C^*_r(\fH)$ is again a state on $C^*_r(\fH)$, $(\varphi^{\pi_k}_{\xi_i,\xi_i})^k\in \ell^1(\fH)\cap P(\fH)\subseteq P_r(\fH)$ for all $i$. Then, for each $i$, $(\varphi^{\pi_k}_{\xi_i,\xi_i})^k = (\id\otimes \varphi_i)(W_\fH)$ for some state $\varphi_i\in S(C^*_r(\fH))$.
    
    It is straightforward to check that $\ell^\infty(\fH) \cong \prod_{\pi\in \mathrm{Irr}(\widehat{\G})} B(P_\omega H_\pi)$. Let $P_\pi\in Z\ell^\infty(\fH)$ be the minimal central projection corresponding to $B(P_\omega H_\pi)$. Then $P_\pi \varphi^{\pi_k}_{\xi_i,\xi_i} \to^{wk^*} P_\pi$, from which we have $P_\pi \varphi^{\pi_k}_{\xi_i,\xi_i} \to^{\|\cdot\|_\infty} P_\pi$ and with which we have $P_\pi (\varphi^{\pi_k}_{\xi_i,\xi_i})^k \to^{\|\cdot\|_\infty} P_\pi$ for all $\pi\in \mathrm{Irr}(\widehat{\G})$. As a result, for any $f\in \ell^1_c(\fH)$, $(f\otimes \widehat\epsilon^k_\fH)(U^\fH_{\pi_k})= \lim_i(f\otimes \varphi_i)(W_\fH)$ and then using norm density of $\lambda_\fH(\ell^1_c(\fH))$ in $C^*_r(\fH)$, we obtain that $\widehat\epsilon^r_{\fH} := wk^*\lim_i\varphi_i\in P_r(\fH) = S(C^*_r(\fH))$ is a continuous extension of the counit, as desired.

    \item Since $c_c(\fH)\subseteq \ell^p(\fH)\subseteq \ell^2(\fH)$, $C^*_{\ell^p}(\fH)$ is a CQH $C^*$-algebra and so there exists canonical quotient maps $C^*_r(\fH)\to C^*_{\ell^p}(\fH)\to C^*_r(\fH)$. This implies $C^*_{\ell^p}(\fH) = C^*_r(\fH)$.
\end{enumerate}
\end{proof}
\begin{defn}
    We say $\fH$ has the {\it integrable Haagerup property (IHAP)} if there exists a net $(\varphi_i)\subseteq \cup_{1\leq p < \infty}P_{\ell^p}(\fH)$ such that $\varphi_i\star f\to f$ (in norm) for all $f\in A(\fH)$.
\end{defn}
In what follows, we say $C^*_{\ell^p}(\fH)$ and $C^*_{\ell^q}(\fH)$ are mutually {\it non-canonically isomorphic} if the quotient maps obtained in Theorem~\ref{Lp Reps of H} by extending the identity map on $\C[\fH]$ are non-injective.
\begin{prop}\label{Continuity of Norms}
    If $\fH$ is Kac type and has the IHAP then the map
    $$(0,\infty] \ni p\mapsto \|f\|_{C^*_{\ell^p}(\fH)}\in [0,\infty)$$
    is continuous.
\end{prop}
\begin{proof}
    The proof follows verbatim to the proof of \cite[Proposition 4.2 and Corollary 4.3]{SW24} where the classical H\"older's inequality is replaced with the noncommutative analogue.
\end{proof}
Hence as a consequence of the above proposition and the intermediate value theorem, we obtain the desired result.
\begin{cor}\label{Exotic CQH C*algebras}
    Let $\G$ be a discrete quantum group and $\fH$ be a Kac type double coset dual of $\G$ with the IHAP. If $\widehat{\fH}$ is non-coamenable then there exists $2^{\chi_0}$ non-canonically isomorphic exotic CQH $C^*$-algebras of the form $C^*_{\ell^p}(\fH)$. 
\end{cor}
Note the special case where $\G = \fH$ is a non-amenable, Kac type discrete quantum group with the IHAP.

For the rest of this subsection, we illustrate the application of the above corollary to the problem of finding exotic CQG $C^*$-algebras.

It is well-known that given a von Neumann algebra equipped with a normal semifinite trace $M$ together with a von Neumann subalgebra $N\subseteq M$ that is equipped with a trace preserving conditional expectation $E : M\to N$, then there is a contractive projection $E_p : L^p(M)\to L^p(N)$ for every $1\leq p < \infty$. We require a mild variation of this result in a case where the unit of $N$ does not coincide with the unit of $M$.

In what follows, we will define the map $E_p : \ell^p(\G)\to \ell^\infty(\fH)$, $E_p(x) = P_\omega x P_\omega$.
\begin{lem}\label{Compressions of Lp spaces}
    Let $\G$ be a Kac type DQG and $\fH$ a Kac type double coset of $\G$. We have that $E_p(\ell^p(\G)) = \ell^p(\fH)$ for any $1\leq p <\infty$.
\end{lem}
\begin{proof}
    We will prove that $E_p : c_c(\G) \to c_c(\fH)$ is contractive with respect to the $\ell^p$-norms. The result then follows. Let $1\leq q < \infty$ such that $\frac{1}{p}+\frac{1}{q} = 1$ and $x\in \ell^p(\G)$ and $y \in \ell^q(\fH)$. Then, by H\"older's inequality,
    \begin{align*}
        |\psi_\fH(yP_\omega xP_\omega)| = |\psi_\G(P_\omega yP_\omega x)| \leq \|P_\omega y P_\omega\|_{\G, q} \|x\|_{\G,p}= \|y\|_{\fH, q} \|x\|_{\G,p}.
    \end{align*}
    This shows the desired result.
\end{proof}

\begin{prop}\label{Embedding Proposition}
    Let $\G$ be a Kac type DQG and $\fH$ a double coset dual of $\G$. Let $1\leq p < \infty$. There exists an injective $*$-homomorphism $C^*_{\ell^p}(\fH)\to C^*_{\ell^p}(\G)$ extending the inclusion map $\C[\fH]\to \C[\G]$.
\end{prop}
\begin{proof}
    First, let $(\pi, H_\pi)$ be an $\ell^p(\G)$-representation of $\G$. Using the fact that $U_{\pi|_\fH} = (P_\omega\otimes 1)U_\pi(P_\omega\otimes 1)$ and $\ell^p(\fH) = P_\omega\ell^p(\G)P_\omega$ from Lemma~\ref{Compressions of Lp spaces}, it can be easily checked that $(\pi|_\fH, H_\pi)$ is an $\ell^p(\fH)$-representation. It follows that $\|a\|_{C^*_{\ell^p}(\G)}\leq \|a\|_{C^*_{\ell^p}(\fH)}$ for every $a\in \C[\fH]$. Now, let $\varphi\in \ell^p(\fH)\cap P(\fH)\subseteq\ell^p(\G)\cap P(\G)$. The GNS representations $(\pi^\G_\varphi, H^\G_\varphi)$ and $(\pi^\fH_\varphi, \fH^\fH_\varphi)$ on $\C[\G]$ and $\C[\fH]$ respectively are an $\ell^p(\G)$-representation and an $\ell^p(\fH)$-representation respectively using Lemma~\ref{Extending Lp Representations}. Note that $\|\pi^\fH_\varphi(a)\|\leq \|\pi^\G_\varphi(a)\|$ for all $a\in \C[\fH]$. By the remark in the paragraph above Theorem~\ref{Lp Reps of H}, $\|a\|_{C^*_{\ell^p}(\fH)}\leq \|a\|_{C^*_{\ell^p}(\G)}$ for every $a\in \C[\G]$.
\end{proof}
This next corollary shows the desired application of our main result above. Namely, we have potentially established a systematic approach for obtaining exotic CQG $C^*$-algebras of not necessarily Kac type CQGs. Unfortunately, given a CQH $C^*$-algebra $C^*_\pi(\fH)$, we do not know how to find a corresponding CQG $C^*$-algebra $C^*_\pi(\G)$ such that $C^*_\pi(\fH)\subseteq C^*_\pi(\G)$. It, however, definitively gives a new systematic approach for finding exotic CQG $C^*$-algebras in the Kac case.
\begin{cor}
    Let $\G$ be a DQG and $\fH$ a Kac type double coset dual of $\G$ with the IHAP. Suppose that $\widehat{\fH}$ is non-coamenable. If for every $1\leq p < \infty$ there exists a CQG $C^*$-algebra $C^*_p(\G)$ and injective $*$-homomorphism $C^*_{\ell^p}(\fH)\to C^*_p(\G)$ extending the inclusion map $\C[\fH]\to \C[\G]$, then $\G$ admits $2^{\aleph_0}$ non-canoncially isomorphic exotic CQG $C^*$-algebras of the form $C^*_p(\G)$.
\end{cor}

\subsection{Application: Free unitary discrete quantum groups}
Let $2 \le N \in \N$ and   $F\in \mathrm{GL}_N(\C)$ be such that $F\overline{F} = \pm 1$.   The free orthogonal compact quantum group (with parameter $F$) is the compact matrix quantum group $O^+_F = \widehat{\F O_F}$ given by the universal $C^*$-algebra:
\begin{align*}
    C^*(\F O_F) = C_u(O^+_F) := C^*(\{ v_{i,j} : V = [v_{i,j}]_{i,j=1}^N ~ \text{is unitary and} ~ V = F\overline{V}F^{-1}\}).
\end{align*}
The free unitary compact quantum group (with parameter $F$) is the compact matrix quantum group $U^+_F = \widehat{\F U_F}$ given by the universal C*-algebra:
\begin{align*}
    C^*(\F U_F) = C_u(U^+_F) := C^*(\{ u_{i,j} : U = [u_{i,j}]_{i,j=1}^N ~ \text{and} ~ FUF^{-1} ~ \text{are unitary}\}).
\end{align*}
We call the duals $\F O_F$ and $\F U_F$ the free orthogonal discrete quantum groups and free unitary discrete quantum groups respectively.

We have that $O^+_F$ identifies as a quantum subgroup of $U^+_F$ by the map $\pi_{O^+_F} : C^*(\F U_F)\to C^*(\F O_F), u_{i,j}\mapsto v_{i,j}$. The condition $F\overline{F} = \pm 1$ ensures that $U$ and $V$ are irreducible representations, which is important for the next paragraph.

For some scalar $\lambda >0$, the matrix $Q_u = \lambda\overline{F^*F} = Q_v$ is then the (unique) modular matrix for $U$ and $V$ respectively, which, for example, satisfies $(\id\otimes \sigma^{U^+_F}_{i})(U) = Q_u^{-1} U Q^{-1}_u$ and $(\id\otimes \sigma^{O^+_F}_{i})(V) = Q_v^{-1}V Q^{-1}_v$. Consequently,
$$(\id\otimes \pi_{O^+_F})((\id\otimes \sigma^{U^+_F}_{i})(U) = Q_u^{-1} (\id\otimes \pi_{O^+_F})(U) Q^{-1}_u = (\id\otimes \sigma^{O^+_F}_{i})(V).$$
Since the coefficients of $U$ and $V$ generate $\mathcal{O}(U^+_F)$ and $\mathcal{O}(O^+_F)$ respectively, we deduce that $\pi_{O^+_F}\circ\sigma^{U^+_F}_i|_{\mathcal{O}(U^+_F)} = \sigma^{O^+_F}_i\circ\pi_{O^+_F}|_{\fO(U^+_F)}$.
\begin{lem}\label{IHAP passes to subgroups}
    Let $\G$ be a discrete quantum group and $\fH$ be a Kac type double coset dual. If there exists a net $(\varphi_i)\subseteq P(\G)$ such that for all $i$, $\psi_L(|\varphi_i|^p) < \infty$ for some $1\leq p < \infty$ and $\varphi_i\star f\to f$ for every $f\in A(\G)$ then $\fH$ has the IHAP.
\end{lem}
\begin{proof}
    Using Lemma~\ref{Compressions of Lp spaces}, it is straightforward to check that the states $\varphi^{\widehat{\fH}}_i = \omega\star \varphi_i\star\omega\in A(\fH)$ define a net such that $(\varphi^{\widehat{\fH}}_i)\subseteq \cup_{1\leq p < \infty}P_{\ell^p}(\fH)$ and $\varphi^{\widehat{\fH}}_i\star f\to f$ for all $f\in A(\fH)$.
\end{proof}

\begin{prop}
    The double coset space $O^+_F\setminus U^+_F / O^+_F$ is non-coamenable, Kac type, and its dual has the IHAP.
\end{prop}
\begin{proof}
    It follows from the observations at the beginning of this section and from Theorem~\ref{Kac type quotients and KMS states} that $O^+_F\setminus U^+_F / O^+_F$ is Kac type. It is known that $O^+_F\setminus U^+_F$ is noncoamenable and hence $O^+_F\backslash U^+_F / O^+_F$ is non-coamenable; this is easily observed by the fact that $C^*_r(\F U_F)$ is simple \cite{Ban97} (cf. \cite{AK24}).    
 To conclude, we  just need to find a net $(\varphi_t)\subset P(\F U_F)$ satisfying the condition in Proposition~\ref{IHAP passes to subgroups}.     
 
 We start with the fact  that $U^+_F$ is the {\it free complexification} of $O^+_F$ \cite[Theorem 1]{Ban97} .  That is, $C^*(\F U_F)$ can be identified with the C*-subalgebra of the unital free product $C(\T)* C^*(\F O_F)$ via the mapping $u_{ij}\mapsto zv_{ij}$, where $z \in C(\T)$ is the identity function, and $U = [u_{ij}],V = [v_{ij}]$ are the fundamental representations of $U_F^+, O^+_F$, respectively.  At the level of discrete quantum groups, $\F U_F$ can equivalently be described as follows: Consider the free product discrete quantum group $\Z * \F O_F$ and denote its compact dual by $\mathbb T \widehat{*} O^+_F$ \cite[Section 7]{DFSW16}, \cite{Wa95b}.  The (non-trivial) irreducible representations of $\mathbb T \hat{*} O^+_F$ are given by the alternating tensor products of non-trivial irreducible representations of $\T$ and $O^+_F$, and $\F U_F$ is the discrete quantum subgroup of $\Z * \F O_F$ associated to the full subcategory of representations generated by the tensor product representation $z \otop V = [zv_{ij}]$ of $\T\hat{*}O^+_F$.  Set $N_q = \Tr(F^*F)$, and let $p_n$ denote the $n$th Chebychev polynomial of the second kind (defined by $p_0 = 1, p_1(x) = x, xp_n(x) = p_{n+1}(x) + p_{n-1}(x)$).  (Note that $N_q > 2$, since we assume $\F U_F$ to be non-Kac type).  As was shown in \cite[Theorem 17]{DFY13}, the functions \[\psi_t:\mathbb N_0 \cong \text{Irr}(O^+_F)\to [0,1], \quad t \in [0,N_q]\] given by 
    \[\psi_t(n) = \frac{p_n(t)}{p_n(N_q)}, \qquad n\in \N_0.\]
    define a central net $(\psi_t) = (\psi_t(n)p_n)_{n \in \mathbb N_0} \subset P(\F O_F)$ such that $\psi_t \to \epsilon$ pointwise as $t \to N_q$. 
    For $r \in (0,1)$, we consider the usual Poisson kernel $q_r \in P(\Z)$ defined by $q_r(n) = r^{|n|}$, $n \in \Z$.  We then consider the free product positive definite function $q_r \diamond \psi_t \in P(\Z * \F O_F)$ (the conditionally free product relative to the Haar states \cite[Definition 7.5]{DFSW16}).  Since both $p_r$ and $\psi_t$ are central positive definite functions, it follows from \cite[Lemma 7.6]{DFSW16} that $p_r \diamond \psi_t$ is central as well.  Since $\F U_F$ is a  quantum subgroup of $\Z * \F O_F$, we can restrict    $p_r \diamond \psi_t$ to $C^*(\F U_F)$ and regard it from now on as a central element of $P(\F U_F)$.      

    Now we use the identification $\text{Irr}(U^+_F) \cong \F_2^+ = \langle \alpha, \bar \alpha \rangle$, the free semigroup on generators $\alpha, \bar \alpha$ \cite{Ban97}.  The identification is induced by the map $U \mapsto \alpha$, $\bar U \mapsto \bar \alpha$, where $U$ is the fundamental representation of $U^+_F$, and $\bar U$ is its conjugate. With this identification,  central elements of $P(\F U_F)$ can be identified with functions on $\F_2^+$.  Using  \cite[Proposition 5.8]{Bra12}, we can fix $t_0 \in (2,N_q)$ and $C_{t_0} > 0$, and find an increasing continuous function  $r: [t_0, N_q) \to (0,1)$ such that $\lim_{t \to N_q} r(t) \to 1$ and 
    for each $g \in \F_2^+$, $\varphi_t: = q_{r(t)}\diamond \psi_t$ satisfies the inequality
    \[0 \le \varphi_t(g) \le C_{t_0}\Big(\frac{t}{N_q}\Big)^{|g|}, \qquad g \in \F_2^+, t \in [t_0, N_q). \]
      From this bound, it follows easily that $\psi_L(|\varphi_t|^p) < \infty$ some $p < \infty$.  Since also $\varphi_t \to \epsilon$ pointwise as $t \to N_q$,  $(\varphi_t)_{t \ge t_0}$ is our required net. 

\end{proof}
As a consequence of the above proposition and Corollary~\ref{Exotic CQH C*algebras}, we thus have the following.
\begin{thm}\label{Exotic CQH Examples}
    There exists $2^{\chi_0}$ non-canonically isomorphic exotic CQH $C^*$-algebras of the form $C^*_{\ell^p}(\widehat{O^+_F\backslash U^+_F / O^+_F})$.
\end{thm}

\section{Properties of exotic CQG $C^*$-algebras I}
\label{sec:properties1}

In this section we establish several  structural properties for $\ell^p$-$C^*$-algebras of Kac type DQGs and make connections to a related, yet mysterious,  class of $C^*$-algebras interpolating between $C^*(\G)$ and $C^*_r(\G)$,  using representations coming from a quantum group generalization of {\it symmetrized $p$-pseudofunctions} $\PF_p^*(\G)$ (see \cite{SW20,SW24} for the classical group version). We make connections between the pseudofunction $C^*$-algebras $C^*_{\PF_p^*(\G)}(\G)$ and their $\ell^p$ cousins. These connections will allow us to use interpolation arguments to prove analogues of Powers' averaging technique and unique trace for $C^*_{\ell^p}(\G)$.

\subsection{$C^*$-algebras from symmetrized $p$-pseudofunctions} \label{sec:pseudo}
\label{sec:pseudofunction}
We will begin by defining the algebra of symmetrized $p$-pseudofunctions on a Kac type DQG $\G$.  For case of classical groups $G$, see \cite{SW20, SW24}. We will then use this algebra to build more examples of exotic $C^*$-completions of $\C[\G]$ and study properties relating to simplicity of the associated reduced $C^*$-algebras.

Assume $\G$ is a Kac type DQG. Denote the homomorphism
$$\lambda_\infty : \ell^1(\G)\to \mathcal{B}(\ell^\infty(\G)), \lambda_\infty(f)x = x\star(f\circ S),$$
where $S$ denotes the (unitary) antipode of $\G$.
Now consider the natural embedding  $\ell^1(\G)\hookrightarrow \ell^\infty(\G)$, given by $\ell^1(\G) \owns f \mapsto x \in \ell^\infty(\G)$.  Here $x\in \ell^\infty(\G)$ is the unique element determined by $f(z)=  \psi(zx)$ for all $z \in \ell^\infty(\G)$.  We write $f = w_x$, when we want to keep track of this embedding. It was shown in \cite{brannancv} that for $g \in \ell^1(\G)$, $g\star f = w_{x\star(g\circ S)} = w_{\lambda_\infty(g)(x)}$.  I.e., the left action $\lambda_\infty$ of $\ell^1(\G)$ on $\ell^\infty(\G)$ and the left convolution action $\lambda_1$ of $\ell^1(\G)$ on itself are compatible in the sense of Banach space interpolation. By interpolating between $\ell^\infty(\G)$ and $\ell^1(\G)$, for $p\in [1,\infty]$ we obtain a contractive homomorphism $\lambda_p : \ell^1(\G)\to \mathcal{B}(\ell^p(\G))$.
We note that since $\G$ is of Kac type, we have $\|\lambda_1(f)^*\| = \|\lambda_\infty(f^\#)\|\leq \|f\circ S\| = \|f\|_1$ and $\langle \lambda_p(f)x,y\rangle =  \psi(((f\circ S)\otimes \id)((1\otimes y^*)\Delta(x))) = \psi((f \otimes \id)(\Delta(y^*)(1\otimes x))) =\langle x,\lambda_q(f\circ S)y\rangle$. This shows the following.
\begin{prop}\label{HolderConjugateReps}
    Let $1\leq p < \infty$ and $q$ be its H\"older conjugate. We have that $\lambda_p(f)^* = \lambda_q(f^\#)$ for all $f\in \ell^1(\G)$.
\end{prop}
We now define the  algebra of {\it $p$-pseudofunctions} of $\G$ to be the Banach algebra, $\PF_p(\G) = \overline{\lambda_p(\ell^1(\G))}\subseteq\mathcal{B}(\ell^p(\G))$. Since the involution on $\ell^1(\G)$ does not extend to an isometry on $\PF_p(\G) \subset \mathcal B(\ell^p(\G))$ in general, we consider the symmetrized version which will give us a Banach $*$-algebra.

Given the Holder conjugate $q$ of $p$, define a norm on $\ell^1(\G)$ by 
$$\|f\|_{\PF^*_p(\G)} := \max\{ \|\lambda_p(f)\|, \|\lambda_q(f)\|\} = \max \{\|\lambda_p(f)\|, \|\lambda_p(f^\#)\|\}.$$
By the same proof as \cite[Proposition 4.2]{SW20}, we get the following.
\begin{prop}
    Let $1\leq p < \infty$. We have that $\ell^1(\G)$ is a normed $*$-algebra with respect to $\|\cdot\|_{\PF^*_p(\G)}$ and the usual convolution and involution. We let $\PF_p^*(\G)$ denote the completion of $\ell^1(\G)$ with respect to $\|\cdot\|_{\PF^*_p(\G)}$ and call it the Banach $*$-algebra of {\it symmetrized $p$-pseudofunctions of $\G$}.
\end{prop}
Note that, clearly, $\PF_p(\G)\cong \PF_q(\G)$ as Banach $*$-algebras where $q$ is the H\"older conjugate of $p$. Furthermore, $C^*_r(\G) = \PF_2^*(\G)$ and $\ell^1(\G) = \PF_1^*(\G)$.

We say a Banach $*$-algebra $A$ is {\it $*$-semisimple} if
$$A_R := \bigcap\{\ker\pi : \pi : A\to \mathcal{B}(\mathcal{H}) ~ \text{is a $*$-representation on the Hilbert space} ~ \mathcal{H}\} = \{0\}.$$
An important feature of $*$-semisimple Banach $*$-algebras for us is that they embed injectively into their enveloping $C^*$-algebras. This and the other main properties of symmetrized $p$-pseudofunctions are summarized in this next proposition.
\begin{prop}\label{SpectralInterpolation}
    Let $\G$ be a unimodular DQG and $1\leq p_1\leq p_2\leq p_3\leq \infty$. The following hold:
    \begin{enumerate}
        \item $\PF^*_p(\G) = \PF_q^*(\G)$ is $*$-semisimple for all $1 \le p \le \infty$ and $\frac{1}{p} + \frac{1}{q} = 1$;
        \item $\|f\|_{\PF^*_{p_2}(\G)}\leq \|f\|_{\PF^*_{p_1}(\G)}^{1-\theta} \|f\|_{\PF^*_{p_3}(\G)}^{\theta}$, where $0 < \theta < 1$ satisfies $\frac{1}{p_2} = \frac{1-\theta}{p_1} + \frac{\theta}{p_3}$;
        \item the identity map on $\ell^1(\G)$ extends to an injective contractive $*$-homomorphism $\PF^*_{p'}(\G)\to \PF^*_{p}(\G)$ with dense range whenever $1\leq p'\leq p\leq 2$;
        \item $\G$ is amenable if and only if the counit of $\widehat{\G}$ extends to a $*$-representation $\PF^*_p(\G) \to \C$ for some $1 < p \le 2$.
    \end{enumerate}
\end{prop}
\begin{proof}
    The proof of items $1$, $2$, and $3$ follow similarly to the proof of \cite[Proposition 4.5]{SW20}.

    For part $4$, assume $\G$ is not amenable and $1 < p \le 2$.  Then $\widehat{\epsilon}$ does not continuously extend to $C^*_r(\G) = \PF_2^*(\G)$.  I.e., there exists $f\in\ell^1(\G)$ such that $\|\lambda_2(f)\| < |\widehat{\epsilon}(\lambda(f))| = |f(1)|\leq \|f\|_1$. If $p=2$, we are done.  Otherwise,  choose $\theta\in (0,1)$ such that $\frac{1}{p} = \frac{1-\theta}{1} + \frac{\theta}{2}$. Then $\|f\|_{\PF_p^*(\G)}\leq \|f\|_{\PF_1^*(\G)}^{1-\theta}\|\lambda(f)\|^\theta < |\widehat\epsilon(f)|$. Since $*$-representations of Banach $*$-algebras are contractive, the counit fails to extend to $\PF_p^*(\G)$. The converse follows immediately because of the contractive inclusion $\PF_p^*(\G)\to C^*_r(\G)$.
\end{proof}

Since $\PF_p^*(\G)$ is $*$-semisimple, we have that $\PF_p^*(\G)$ embeds injectively into its enveloping $C^*$-algebra, which we denote by $C^*_{\PF_p^*}(\G)$. More precisely,
$$\PF_p^*(\G) \owns T\mapsto \|T\|_{C_{\PF_p^*}} = \sup\{ \|T\| : \|\cdot\| ~ \text{is a $C^*$-seminorm on } \PF_p^*(\G)\}$$
is a $C^*$-norm on $\PF_p^*(\G)$ and $C^*_{\PF_p^*}(\G) = \overline{\PF_p^*(\G)}^{\|\cdot\|_{\PF_p^*}}$. Note that one can equivalently regard $\PF_p^*(\G)$ and $C^*_{\PF_p}(\G)$ as completions of $\C[\G]$ under the $\ast$-algebra identifications $\ell^1_c(\G) \cong \C[\G]$.  Thanks to the equality $\PF_p^*(\G) = \PF_q^*(\G)$ for conjugate exponents $1 \le p,q \le \infty$, it suffices to consider $C^*_{\PF_p^*}(\G)$ for $p \ge 2$.  

We will spend the remainder of this and the next subsection establishing relationships between the $C^*$-algebras $C^*_{\PF_p^*}(\G)$ and $C^*_{\ell^p}(\G)$ for general Kac type DQG $\G$.  We begin with a lemma showing that $C^*_{\ell^p}(\G)$ is always a canonical quotient of $C^*_{\PF_p}(\G)$. 

\begin{lem}\label{PFp to lp Quotients}
     Let $\G$ be a unimodular DQG and $2\leq p$. The identity map on $\C[\G]$ extends to a contractive $*$-homomorphism $\PF^*_p(\G)\to C^*_{\ell^p}(\G)$ with dense range. In particular, the identity map on $\C[\G]$ extends to a surjective $*$-homomorphism $C^*_{\PF_p^*}(\G)\to C^*_{\ell^p}(\G)$.
\end{lem}
\begin{proof}
    Let $q$ be the Holder conjugate of $p$ and fix $f\in \ell^1_c(\G)$. Thanks to \cite[Lemma 4.6]{brannancv}, for any $\ell^p$-reprsentation $\pi$,
    $$\|\pi(f)\| \leq \liminf_{n\to\infty}\|(f^{\#}\star f)^{\star n}\|^{\frac{1}{2n}}_{\ell^q(\G)}.$$
    Therefore,
    \begin{align*}
        \|f\|_{C^*_{\ell^p}(\G)} &\leq \liminf_{n\to\infty}\|(f^{\#}\star f)^{\star n}\|^{\frac{1}{2n}}_{\ell^q(\G)}
        \\
        &\leq \liminf_{n\to\infty}\|\lambda_q((f^{\#}\star f)^{\star (n-1)})\|^{\frac{1}{2n}}_{B(\ell^q(\G))}\|f^{\#}\star f\|^{\frac{1}{2n}}_{\ell^q(\G)}
        \\
        &\leq \|\lambda_q((f^{\#}\star f)\|_{B(\ell^q(\G))}^{\frac{1}{2}}
        \\
        &\leq \|\lambda_q(f^{\#})\|_{B(\ell^q(\G))}^{\frac{1}{2}}\|\lambda_q(f)\|_{B(\ell^q(\G))}^{\frac{1}{2}}
        \\
        &= \|\lambda_p(f)\|_{B(\ell^p(\G))}^{\frac{1}{2}}\|\lambda_q(f)\|_{B(\ell^q(\G))}^{\frac{1}{2}} \leq \|f\|_{PF_p^*(\G)}.
    \end{align*}
\end{proof}

Combining Lemma \ref{PFp to lp Quotients} and Proposition \ref{SpectralInterpolation}, we obtain the following: 

\begin{prop}\label{Quotient Maps of PFunctions}
    Let $\G$ be a Kac type DQG and $2\leq p\leq q \le \infty$. The identity map on $\C[\G]$ extends to a sequence of quotient maps
    $$C^*(\G) \to C_{\PF^*_q}^*(\G)\to C^*_{\PF_p^*}(\G) \to C^*_r(\G)$$
    such that
    \begin{enumerate}
        \item $C^*_{\PF^*_2}(\G) = C^*_r(\G)$;
        \item $C_{\PF^*_\infty}^*(\G) = C^*(\G) = C_{\PF^*_1}^*(\G)$;
        \item If $C_{\PF_p^*}(\G) = C^*(\G)$ for some $p < \infty$, then $\G$ is amenable;
        \item If $C^*_{\ell^p}(\G)$ is an exotic CQG $C^*$-algebra for some $2 < p < \infty$, then  $C^*_{\PF_p^*}(\G)$ is  {\it exotic} in the sense that the canonical quotient maps \[C^*(\G) \to C^*_{\PF^*_p}(\G) \to C^*_r(\G)\]
        are non-injective.
    \end{enumerate}
\end{prop}

\begin{proof}
The existence of the claimed sequence of quotient maps of $C^*$-algebras follows immediately from the definition of $C^*_{\PF_p^*}(\G)$ and part 3 of Proposition \ref{SpectralInterpolation}.   Parts 1-3 of proposition follow directly from the definitions. To establish part 4, note that Lemma \ref{PFp to lp Quotients} together with the fact that $C^*_{\ell^p}(\G)$ is exotic implies that the quotient map $C^*_{\PF^*_p}(\G) \to C^*_r(\G)$ is non-injective.  Since $C^*_{\ell^p}(\G)$ is exotic, $\G$ is non-amenable, and therefore the counit $\widehat\epsilon$ does not extend  continuously to $C^*_{\PF^*_p}(\G)$ by part 4 of Proposition \ref{SpectralInterpolation}. In particular, the canonical map $C^*(\G) \to C^*_{\PF^*_p}(\G)$ cannot be injective.   
\end{proof}

\begin{remark} \label{rem:are they CQG?}
    For many examples of discrete groups $G$ it has been shown that $C^*_{\PF^*_p}(G)$ and $C^*_{\ell^p}(G)$ are canonically isomorphic, i.e., the quotient map in Lemma \ref{PFp to lp Quotients} is injective (see e.g. \cite[Theorem 5.3]{SW24}). In fact, there are currently  no known examples where the quotient map  $C^*_{\PF^*_p}(G) \to C^*_{\ell^p}(G)$ is non-injective.

    For general discrete quantum groups $\G$ of Kac type, we don't know if $C^*_{\PF^*_p}(\G)$ is a CQG algebra for $p\ne 1,2,\infty$.  That is, it is unclear to us whether or not the comultiplication $\Delta_{\widehat{\G}}:\C[\G] \to \C[\G] \otimes \C[\G]$ continuously extends to the completions $C^*_{\PF^*_p}(\G)$.  In the next section, we are able to circumvent this issue in certain cases by working with discrete quantum groups with the {\it rapid decay property (RD)}.  For DQGs $\G$ with (RD) and the integrable Haagerup property (IHAP), we establish the canonical isomorphism $C^*_{\PF^*_p}(\G) = C^*_{\ell^p}(\G)$ (see Corollary \ref{cor:equality}). 
  
\end{remark}

\begin{remark} \label{rem:true for DG}
For classical discrete groups $G$, it turns out that $C^*_{\PF^*_p}(G)$ is always is a CQG algebra, independently of whether or not we have a canonical isomorphism $C^*_{\PF^*_p}(G) = C^*_{\ell^p}(G)$.   Indeed, for $p \in [1,\infty]$, one can define an invertible isometry $W_p \in \mc B(\ell^p(G \times G))$ by $W_pf(s,t) = f(s,st)$  for $f \in \ell^p(G \times G)$.   Note that $W_p^{-1}$ is given by $W_p^{-1}f(s,t) = f(s,s^{-1}t)$ and $W_p^* =W_q^{-1}$ where $q$ is the conjugate exponent to $p$.  One can then define unital isometric homomorphism $\Delta_p:\mc B(\ell^p(G)) \to \mc B(\ell^p(G \times G))$  by setting 
\[\Delta_p(T) = W_p^{-1} (T \otimes 1)W_p.\]
A direct computation shows that $\Delta_p(\lambda_p(g)) = \lambda_p(g) \otimes \lambda_p(g) = \lambda_p((g,g)) \in \PF_p(G \times G)$ for each $g \in G$.  So by continuous linear extension, we can restrict $\Delta_p$ to obtain a unital isometric homomorphism  $\Delta_p: \PF_p(G) \to \PF_p(G \times G)$ which extends the usual coproduct on $\C[G]$.  Since we also have 
\begin{align*}
    \|\Delta_p(\lambda_p(f^\#))\|& = \|\Delta_p(\lambda_p(f^\#))^*\| 
    = \|W_p^*(\lambda_p(f^\#)^* \otimes 1) (W_p^{-1})^*\| = \|W_q^{-1} (\lambda_q(f) \otimes 1)W_q\| \\
    &= \|\Delta_q(\lambda_q(f))\|=\|\lambda_q(f)\| 
    = \|\lambda_p(f^\#)\|, \qquad (f\in \ell^1(G)),
\end{align*}
it follows that $\Delta_p$ also induces an isometric unital $*$-homomorphism \[\Delta_p:\PF_p^*(G) \to \PF_p^*(G \times G).\]
By the universal properties of the $C^*$-algebras $C^*_{\PF_p^*}(\cdot)$, we obtain a unital $\ast$-homomorphism 
\[\tilde \Delta: C^*_{\PF_p^*}(G) \to C^*_{\PF_p^*}(G \times G)\]
which extends $\Delta_p$.  Taking $\Delta = \pi \circ \tilde{\Delta}$, 
where $\pi:C^*_{\PF^*_p}(G \times G) \to C^*_{\PF_p^*}(G) \otimes_{\min} C^*_{\PF_p^*}(G)$ is the canonical quotient map, finally gives us our desired coproduct.

We note that when $\G$ is a discrete quantum group such that $\ell^\infty(\G)$ is not subhomogeneous, the extension $\Delta_p$ of the comultiplication on $\C[\G]$ may no longer be bounded on $\PF_p(\G)$ if $p \ne 2$, so the above proof does not generalize. For example, when $p=1$, the statement that $\Delta_1$ is bounded on $\PF_1(\G) = \ell^1(\G)$ is equivalent to saying that that the multiplication map on $\ell^\infty(\G)$ extends  to normal map $\ell^\infty(\G) \overline{\otimes} \ell^\infty(\G) \to \ell^\infty(\G)$.  This can only happen if $\ell^\infty(\G)$ is subhomogeneous.  

\end{remark}

Although we are unable to show that $C^*_{\PF_p^*}(\G)$ is a CQG $C^*$-algebra in general, we can at least conclude that in the presence of non-amenability and the integrable Haagerup property, the sequence of canonical quotients in Proposition \ref{Quotient Maps of PFunctions} contain infinitely many intermediate algebras.

\begin{cor}
    Let $\G$ be a non-amenaable Kac type DQG with the integrable Haagerup property (IHAP). Then there exists an
    infinite sequence of non-canonically isomorphic intermediate $C^*$-algebras of the form $C^*_{\PF^*_p}(\G)$ lying between $C^*(\G)$ and $C^*_r(\G)$.
\end{cor}
\begin{proof}
    By part 3 of Proposition \ref{Quotient Maps of PFunctions}, we have that  $\|\cdot\|_{C^*_{\PF^*_p}(\G)}\neq \|\cdot\|_{C^*(\G)}$ for all $p\in (2,\infty)$. Fix some $p\in (2,\infty)$. By Corollary~\ref{Continuity of Norms} and Lemma~\ref{PFp to lp Quotients}, $\|\cdot\|_{C^*(\G)} = \sup_{p'\in (p,\infty)}\|\cdot\|_{C^*_{\ell^{p'}}(\G)}\leq \sup_{p'\in (p,\infty)}\|\cdot\|_{C^*_{\PF^*_{p'}}(\G)}$ and hence it cannot be the case that $\|\cdot\|_{C^*_{\PF^*_p}(\G)} = \|\cdot\|_{C^*_{\PF^*_{p'}}(\G)}$ for all $p'\in (p,\infty)$. From here, the conclusion easily follows.
\end{proof}

\subsection{The rapid decay property}\label{sec:RD}

In this section we show that the $p$-pseudofunction $C^*$-algebras and the $\ell^p$-$C^*$-algebras are canonically isomorphic (and hence the former are CQG $C^*$-algebras), under the presence of additional geometric information: namely the rapid decay property (RD) and the integrable Haagerup property relative to a length function witnessing RD.  We begin with a very brief recap of the relevant concepts.  See \cite{V07} for details.

Let $\G$ be a Kac type DQG.  A \textit{(central) length function} on $\G$ is a function $\mc L\colon \text{Irr}\,\widehat{\G}\to [0,\infty)$ such that $\mc L(1)=0$, $\mc L(\pi)=\mc L(\overline \pi)$ for all $\pi \in \text{Irr}(\widehat \G)$ and if $\pi\subset \sigma_1\otimes\sigma_2$, then $\mc L(\pi)\leq \mc L(\sigma_1)+\mc L(\sigma_2)$.

\begin{example}
The relevant example is as follows. Suppose $\G$ is  finitely generated, i.e. there exists a finite, self conjugate subset $D = \bar D\subset \text{Irr}(\widehat \G)$ so that every element of $\text{Irr}( \widehat \G)$ is a subrepresentation of $\pi_1\otimes\cdots\otimes \pi_n$ for some $n\in \N$ and $\pi_1,\ldots,\pi_n\in D$. Set $\mc L_D(1)=0$ and for $\pi\in \text{Irr}(\widehat \G) \backslash \{1\}$, 
$$\mc L_D(\pi)=\min\{n\in \N : \pi\subset\pi_1\otimes\cdots\otimes\pi_n\text{ for some } \pi_1,\ldots,\pi_n\in D \}.$$
 Then $\mc L_D$ is a length function on $\G$.
\end{example}

For each function $\nu\colon\text{Irr}(\widehat \G)\to (0,\infty)$, and $1 \le p < \infty$, we let $\ell^p(\G,\nu)$ denote the {\it $\nu$-weighted noncommutative $\ell^p$-space of $\G$}.  This is the Banach space completion of $C_c(\G)$ with respect to the norm
$$\|x\|_{p,\nu}:=\left(\sum_{\pi} \nu(\pi)^pd_\pi\Tr |x_\pi|^p\right)^{1/p} = \|\nu x\|_{p}.$$  Note that when $\nu = 1$, we recover the usual noncommutative $L^p$-space $\ell^p(\G$).  We also observe the duality $(\ell^p(\G,\nu))^* = \ell^q(\G, \nu^{-1}) = \nu \ell^q(\G)$, the pairing being given by the usual tracial Haar weight: $\langle x,y \rangle = \psi(xy^*)$ for $x \in \ell^p(\G, \nu), y \in \ell^q(\G, \nu^{-1})$.

Now suppose $\mc L$ is a length function on $\G$ and $d > 0$. We consider the weight on $\G$ given by $\omega_{\mc L,d}(\pi)=(1+\mc L(\pi))^d$ for $\pi \in \text{Irr}(\widehat{\G})$.  We say that $\G$ has the \textit{rapid decay property (RD) with respect to $\mc L$} if there exists $d>0$ so that
$$\ell^2(\G,\omega_{\mc L,d})\subset C^*_r(\G).$$  That is, there exists a universal constant $C > 0$ so that $\|\lambda_2(w_x)\|_{C^*_r(\G)} \le C \|x\|_{2,\omega_{\mc L, d}}$ for all $x \in c_c(\G)$.  
The least value $d_0$ such that $\ell^2(\G,\omega_{\mc L,d})\subset C^*_r(\G)$ for every $d>d_0$ is the \textit{rapid decay degree} of $(\G,\mc L)$, which we will denote by $\text{rd}(\G,\mc L)$.

We record here the crucial fact that if $\G$ is finitely generated and $\G$ has the rapid decay property with respect to some length function $\mc L$, then $\G$ has the rapid decay property with respect to $\mc L_D$ for any $D$ as in the previous example \cite[Remark 2.6]{V07}.

\begin{prop} \label{prop:qRD}
    Suppose $\G$ has the rapid decay property with respect to a length function $\mc L$. Let $1 \le q \le 2 \le p \le  \infty$ be H\"older conjugate exponents.  Then
    $$\ell^q(\G,\omega_{\mc L,\frac{2d}{p}})\subset PF^*_p(\G)$$
    for $d>\text{rd}(\G,\mc L).$
\end{prop}

\begin{proof}
    We prove this result using complex interpolation of weighted noncommutative $L^p$-spaces \cite{RX11} (though our setup admittedly does not require the full power of \cite{RX11} since the weights involved are central). Given a function $\nu: \Irrd \to (0,\infty)$, we can view $\nu, \nu^{-1}$ as central $\psi$-measurable operators affiliated with the semifinite von Neumann algebra $(\ell^\infty(\G),\psi)$.  Associated to $\nu$ and $q\in [1,\infty]$ are the {\it left} (or equivalently {\it right} due to centrality) {\it weighted noncommutative $L^q$-spaces} 
    \[ L^q(\nu) = \{x \in \ell^\infty(\G)^\eta: \nu x \in \ell^q(\G)\}, \]
    equipped with the norm $\|x\|_{L^q(\nu)} = \|\nu x\|_q$ and where $\ell^\infty(\G)^\eta$ denotes the algebra of operators in $\ell^\infty(\G)$ that are $\psi$-measurable.  In particular, using our previous notation, we have the isometric identification of Banach spaces $\ell^q(\G,\nu) = L^q(\nu)$. 

    Let $1 \le p_0, p_1  \le \infty$, $0 < \theta < 1$, and $\alpha_0, \alpha_1 \in \mathbb R$.  By \cite[Equation (1.2)]{RX11}, we have the interpolation result 
    \begin{align} \label{dirty-Ricard}(L^{p_0}(\nu^{\alpha_0}), L^{p_1}(\nu^{\alpha_1}))_\theta = L^q(\nu^\alpha) \qquad \text{isometrically},
    \end{align}
    where $q^{-1} = (1 - \theta)p_0^{-1} + \theta p_1^{-1}$ and $\alpha = (1-\theta)\alpha_0 + \theta \alpha_1$. 

 We now specialize to our setting by taking $\nu = \omega_{\mc L, 1} = (1 + \mathcal L), p_0 = 1, p_1 = 2,$ $\alpha_0 = 0$, and $\alpha_1 = d > \text{rd}(\G, \mc L)$. This gives $$\frac{1}{q}=\frac{1-\theta}{1}+\frac{\theta}{2} \iff \theta = \frac2p \quad \text{and} \quad \alpha = \frac{2d}{p}.$$

 In particular, \eqref{dirty-Ricard} with these parameters yields the interpolation result
 \[\ell^q(\G, \omega_{\mc L, \frac{2d}{p}}) = (\ell^1(\G), \ell^2(\G, \omega_{\mc L, d}))_{\theta = \frac2p},\]
after we notice that that $\nu^r = \omega_{\mc L, r}$ for all $r$.
 
At the endpoint $p_0 = 1$, convolution defines a bounded bilinar map $\ell^1(\G) \times \ell^1(\G) \to \ell^1(\G)$.  Similarly, at the endpoint $p_1 = 2$, the rapid decay property ensures that the regular representation $\lambda_2: \ell^1(\G) \to \mc B(\ell^2(\G))$ extends continuously to define a bounded bilinar map $\ell^2(\G, \omega_{\mc L, d}) \times \ell^2(\G) \to \ell^2(\G)$.  Since the unweighted $\ell^q$-spaces also satisfy the interpolation formula $\ell^q(\G) = (\ell^1(\G), \ell^2(\G))_{\theta = \frac2p}$, and all spaces and maps are compatible for interpolation, we may apply bilinear interpolation (see \cite[Section 10.1]{C64} and also \cite[Theorem 2.5]{SW24}) to conclude that the convolution product on $c_c(\G)$ extends continuously to define a bounded bilinear map $\ell^q(\G, \omega_{\mc L, \frac{2d}{p}}) \times \ell^q(\G) \to \ell^q(\G)$.
In other words, there exists $C> 0$ such that \[\|\lambda_q(w_x)\|_{\mc B(\ell^q(\G))} 
\le C\|x\|_{q,\omega_{\mc L, \frac{2d}{p}}}, \qquad  x \in \ell^q(\G, \omega_{\mc L, \frac{2d}{p}}).\]
 Similarly, for the conjugate exponent $p$ and  $x \in \ell^q(\G, \omega_{\mc L, \frac{2d}{p}})$, we have 
\begin{align*}
\|\lambda_p(\omega_x)\|_{\mc B(\ell^p(\G))} &= \|\lambda_q(w_x^\#)\|_{\mc B(\ell^q(\G))} \\
&= \|\lambda_q(w_{S(x^*)})\|_{\mc B(\ell^q(\G))} \\
&\le C\|S(x^*)\|_{q,\omega_{\mc L, \frac{2d}{p}}}\\
&=C\|x\|_{q,\omega_{\mc L, \frac{2d}{p}}},
\end{align*}
where in the second equality we used the easily verified  fact that $\omega_x^\# = \omega_{S(x^*)}$ and the fact that the antipode $S$ and the involution $x \mapsto x^*$ are isometries on the tracial noncommmutative $L^q$-spaces  $\ell^q(\G, \omega_{\mc L, \frac{2d}{p}})$.

In summary we have established the inequality 
\[\|\omega_x\|_{\PF_p^*(\G)} = \max \{\|\lambda_p(\omega_x)\|_{\mc B(\ell^p(\G))}, \|\lambda_q(\omega_x)\|_{\mc B(\ell^q(\G))}\} \le C\|x\|_{q,\omega_{\mc L, \frac{2d}{p}}}, \qquad x \in \ell^q(\G, \omega_{\mc L, \frac{2d}{p}}).\]
This gives the desired continuous inclusion $\ell^q(\G, \omega_{\mc L, \frac{2d}{p}}) \subseteq \PF_p^*(\G)$.
\end{proof}

Before coming to our main result, we need a basic Lemma.

\begin{lem}
    Let $\G$ be a finitely generated Kac type DQG with symmmetric generating set $D$ as above.  Then $$e^{-\mc L_D}\in \bigcup_{p<\infty}\ell^p(\G).$$ 
\end{lem}

\begin{proof}
Let $M=\max\{d_\pi : \pi\in D\}$. Note that if $\pi \in \text{Irr}(\widehat \G)$ has $\mc L_D(\pi) = n$, then there exists $\pi_1, \ldots, \pi_n \in D$ such that $\pi \subset \pi_1 \otimes \ldots \otimes \pi_n$.  In particular, this implies that \[\sum_{\pi \in \text{Irr}  (\widehat \G), \ \mc L_D(\pi) = n} d_\pi \le \sum_{\pi_1, \ldots, \pi_n \in D} d_{\pi_1}\ldots d_{\pi_n} = \Big(\sum_{\pi \in D} d_{\pi}\Big)^n \le \Big (M|D|\Big)^n.\] 
Thus for  $p < \infty$, we obtain
\begin{align*}
\|e^{-\mc L_D}\|_p^p &= \sum_{\pi \in \text{Irr}(\widehat \G)} d_\pi\text{Tr}((e^{-\mc L_D(\pi)}I_\pi)^p) \\
&=\sum_{n \ge 0} e^{-np}\sum_{\pi \in \text{Irr}  (\widehat \G), \ \mc L_D(\pi) = n} d_\pi^2 \\
&\le \sum_{n \ge 0} e^{-np}M\sum_{\pi \in \text{Irr}  (\widehat \G), \ \mc L_D(\pi) = n} d_\pi\\
&\le  \sum_{n \ge 0} e^{-np}M\Big(M|D|\Big)^n.
\end{align*}
This last expression is clearly finite for sufficiently large $p$.
\end{proof}

\begin{remark} \label{rem:exponential-decay}
    Let $\G$ and $D$ be as above and set $p_0=\inf\{p\in (0,\infty) : e^{-\mc L_D}\in\ell^p(\G)\}$. If $p>0$, then $e^{-t\mc L_D}\in \ell^p(\G)$ when $t>p_0/p$ and $e^{-t\mc L_D}\not\in \ell^p(\G)$ when $t<p/p_0$. Let us further assume that there exist central positive definite functions $\varphi_t \in P(\G)$ ($0<t<t_0$) and $C_1>0, C_2>0$ so that
    $$C_1e^{-t\mc L_D}\leq \varphi_t\leq C_2 e^{-t\mc L_D}$$
    for all $0 <t<t_0$. Then $\varphi_t\in \ell^p(\G)$ if and only if $e^{-t\mc L_D}\in \ell^p(\G)$ for all admissible $p,t$. 
\end{remark}

We now come to the main result of the section, which shows that as long as $\G$ has the rapid decay property and an exponentially decaying net $\{\varphi_t\}_t$ witnessing the integrable Haagerup property (in the sense of Remark \ref{rem:exponential-decay}), then one can characterize the normalized positive definite functions on $\G$ that extend to states on $C^*_{\PF_p^*}(\G)$ and $C^*_{\ell^p}(\G)$.

\begin{thm} \label{thm:RD+IHAP}
    Let $\G$ be a finitely generated Kac type DQG with symmetric generating set $D$.  Suppose that $\{\varphi_t\}_{0 < t<t_0}$ is a family of central positive definite functions on $\G$ with the property that there exists $C>0$ so that $0\leq \varphi_t\leq Ce^{-t\mc L_D}$ for all $t > t_0$ and $\lim_{t \to 0}\varphi_t = 1$ in the weak $*$-topology of $B(\G)$.    Then the following statements  are equivalent for a  positive definite function $\varphi \in P(\G)$:
    \begin{enumerate}
        \item $\varphi$ extends to a state on $C^*_{\ell^p}(\G)$
        \item $\varphi$ extends to a state on $C^*_{\PF_p^*}(\G)$
        \item $\varphi\in\omega_{\mc L_D,d}\ell^p(\G)$ for every $d>\frac{2}{p}\text{rd}(G,\mc L_D)$.
        \item $\varphi\in\omega_{\mc L_D,d}\ell^p(\G)$ for some $d>0$.
        \item $\varphi\varphi_t\in \ell^p(\G)$ for every $0 < t < t_0$. 
    \end{enumerate}
\end{thm}

\begin{proof}
    (1 $\Rightarrow$ 2): This is given by Lemma \ref{PFp to lp Quotients}.

    (2 $\Rightarrow$ 3): Let $d>\frac{2}{p}\text{rd}(\G,\mc L_D)$. By Proposition \ref{prop:qRD}, we have  continuous inclusions  with dense range $\ell^q(\G,\omega_{\mc L_D,d}) \subseteq PF_p^*(\G) \subseteq C^*_{\PF_p^*}(\G)$.  Taking duals, we obtain the inclusions
    $$\varphi \in C^*_{\PF_p}(\G)^* \subseteq  PF^*_p(G)^*\subseteq \ell^q(\G,\omega_{\mc L_D,d})^*=\omega_{d,\mc L}\ell^q(\G)$$

    (3 $\Rightarrow$ 4): Trivial.

    (4 $\Rightarrow$ 5): Property 4 implies that $\varphi\in e^{t\mc L_D}\ell^p(\G)$ for every $t_0> t>0$ since $e^{t\mc L_D}$ grows faster than $\omega_{\mc L_D, d}$ for all $t,d$. So for each $0 < t < t_0$, we obtain $\varphi e^{-t\mc L_D}\in \ell^p(\G)$ , which implies $\varphi\varphi_t\in \ell^p(\G)$ since $\varphi_t \le C e^{-t\mc L_D}$.
 
    (5 $\Rightarrow$ 1):  Since $\varphi \varphi_t \in \ell^p(\G)$ for all $t < t_0$ and $\lim_{t \to 0}\varphi\varphi_t = \varphi$ in the weak* topology on $B(\G)$, we obtain that $\varphi \in C^*_{\ell^p}(\G)^*$.   
\end{proof}

\begin{cor} \label{cor:equality}
Under the assumptions of Theorem \ref{thm:RD+IHAP}, we have that the canonical quotient map $C^*_{\PF^*_p}(\G)  \to C^*_{\ell^p}(\G)$  is injective for all $p \in [2,\infty]$.  
\end{cor}

We note that in particular, the hypotheses of Theorem \ref{thm:RD+IHAP} are satisifed for the Kac type free quantum groups $\F O_F$ and $\F U_F$.  Indeed, the rapid decay property was established in \cite{V07} and the existence of the appropriate exponentially decaying positive definite functions  $\varphi_t$ was established in \cite[Sections 5.4 and 5.6]{brannanr}.

\subsection{Powers' averaging property}
\label{sec:powers}
Here we propose an analogue of Powers' averaging property for exotic CQG $C^*$-algebras and show that the $\ell^p$-$C^*$-algebras of discrete quantum groups with Powers' averaging property of the reduced $C^*$-algebra have this property.
\begin{defn}
    Let $A$ be a unital $C^*$-algebra. An {\it action} of a discrete quantum group $\G$ on $A$ is a unital injective $*$-homomorphism $\alpha : A\to M(c_0(\G)\otimes A)$ such that
    \begin{enumerate}
        \item $(\Delta \otimes \id)\circ\alpha = (\id\otimes\alpha)\circ\alpha$;
        \item $\mathrm{Span}(c_0(\G)\otimes 1)\alpha(A) = c_0(\G)\otimes_{min} A$.
    \end{enumerate}
    We call $A$ a {\it $\G$-$C^*$-algebra}.
\end{defn}

Let $(\pi, H_\pi)$ be a unitary representation of $\G$. Define an action $\ad_\pi$ of $\G$ on $C^*_\pi(\G)$ by
$$\ad_\pi(\pi(a)) := U_\pi^*(1\otimes \pi(a))U_\pi = (\id\otimes \pi)(U_\varpi^*(1\otimes a)U_\varpi), ~ a\in C^*(\G).$$
Let $\Prob(\G)\subset \ell^1(\G)$ be the set positive normal functionals on $\ell^\infty(\G)$. Given a $\G$-$C^*$-algebra $A$, denote
$$a\star f = (f\otimes\id)\alpha(a), a\in A.$$
If $(\pi, H_\pi)$ and $(\sigma, H_\sigma)$ are unitary representations such that $\pi\prec \sigma$, then the quotient map $q : C^*_\sigma(\G) \to C^*_\pi(\G)$ satisfies
$$q(\pi(a))\star f = q(\pi(a)\star f), ~ f\in \Prob(\G), a\in C^*(\G).$$

More generally, given $\G$-$C^*$-algebras $A$ and $B$, we say a ucp map $\phi : A\to B$ is $\G$-equivariant if $\phi(a)\star f = \phi(a\star f)$. We will call a $\G$-equivariant ucp map $C^*_\pi(\G)\to \C$ a $\G$-invariant state.

It was shown in \cite[Lemma 5.2]{KKSV22} and \cite[Theorem 3.15]{And24} that the tracial states on $C^*_r(\G)$ are exactly its $\G$-invariant states. The proofs, however, are not specific to $C^*_r(\G)$ and so we state a more general version of this result here.
\begin{lem}\cite[Lemma 5.2]{KKSV22}\label{GInv States and Traces}
    Let $\G$ be a Kac type DQG. Let $(\pi, H_\pi)$ be a unitary representation of $\G$. A state $\tau : C^*_\pi(\G)\to \C$ is $\G$-invariant if and only if it is tracial.
\end{lem}

Now, we introduce our notion of Powers' averaging for arbitrary CQG $C^*$-algebras. For any unitary representation $(\pi, H_\pi)$ where $\lambda\prec\pi$, with slight abuse of notation, we let $\ker_\pi(\lambda)$ be the kernel of some fixed quotient map $\lambda : C^*_\pi(\G)\to C^*_r(\G)$. Note then that $\pi|_{\C[\G]}$ is faithful and we let $\C[\G]$ denote its copy in $C^*_\pi(\G)$.
\begin{defn}
    Let $\G$ be a Kac type DQG and $(\pi, H_\pi)$ a unitary representation such that $\lambda\prec \pi$. Let $h^\pi = h\circ\lambda$. We say $(\G,\pi)$ has {\it Powers' averaging property} if for every $a\in \C[\G]$
    $$\inf_{f\in \Prob(\G)}\|\pi(a\star f) - h^\pi(a)\| = 0.$$
\end{defn}
\begin{remark}
    Consider a discrete group $G$ and a unitary representation $\pi$ of $G$. An analogue of Powers' averaging property was developed in \cite{Ami22} for $C^*_\pi(G)$ in relation to its uniqueness of trace and $C^*$-simplicity, specifically for when $\pi$ is weakly contained in the left regular representation. In contrast, we consider unitary representations that weakly contain the left regular representation, with a special interest in those generating CQG $C^*$-algebras, particularly exotic ones. Note that exotic CQG $C^*$-algebras are never simple, so our situation is different.
\end{remark}
Standard arguments give us the following basic reformulations of Powers' averaging property (see \cite{AndersonS}).
\begin{lem}
    Let $\G$ be a DQG and $(\pi,H_\pi)$ a unitary representation such that $\lambda\prec\pi$. The following are equivalent:
    \begin{enumerate}
        \item $(\G, \pi)$ has Powers' averaging property;
        \item for every $a\in C^*_\pi(\G)$, $\inf_{f\in \Prob(\G)}\|\pi(a\star f) - h^\pi(a)\| = 0$;
        \item for every $a\in \C[\G]\cap \ker(h^\pi)$, $\inf_{f\in \Prob(\G)}\|\pi(a\star f)\| = 0$.
    \end{enumerate}
\end{lem}
We will use the above reformulations liberally.

The following proposition generalizes the classical usage of Powers' averaging.
\begin{prop}\label{PAP and Max Ideals}
    Let $\G$ be a Kac type DQG and $(\pi,H_\pi)$ a unitary representation such that $\lambda\prec\pi$. Suppose $(\G, \pi)$ has Powers' averaging property. Then $\ker_\pi(\lambda)$ is the unique maximal ideal of $C^*_\pi(\G)$ and $C^*_\pi(\G)$ has a unique trace.
\end{prop}
\begin{proof}
    Let $J\triangleleft C^*_\pi(\G)$ be a proper closed ideal. Take $a\in J$. By definition, there exists a net of states $(f_\alpha)\subseteq \Prob(\G)$ such that $\|(a^*a)\star f_\alpha - h^\pi(a^*a)\| \to 0$. Since $(a^*a)\star f_\alpha\in J$ for all $\alpha$, $h(a^*a)\in J$, which is only possible if $h^\pi(a^*a) = 0$ or $J = C^*_r(\G)$. This shows $a^*a\in \ker_\pi(\lambda)$ and so $a\in \ker_\pi(\lambda)$.

    Now, let $\tau : C^*_\pi(\G)\to \C$ be a tracial state. It is $\G$-invariant because of Lemma~\ref{GInv States and Traces}. For $a\in C^*_\pi(\G)$, find a net $(f_\alpha)\subseteq \Prob(\G)$ such that $a\star f_\alpha\to h^\pi(a)$. Then, $\tau(a) = \tau(a\star f_\alpha) \to h^\pi(a)$. This shows $\tau = h^\pi$.
\end{proof}
It is obvious that $\ker_\pi(\lambda)$ is a maximal ideal if and only if $C^*_r(\G)$ is simple. Whether or not simplicity of $C^*_r(\G)$ implies $C^*_\pi(\G)$ has a unique maximal ideal is unclear. Then, from Proposition~\ref{PAP and Max Ideals} we see that Powers' averaging property of $(\G,\pi)$ implies simplicity and the unique trace property of $C^*_r(\G)$.
\begin{remark}\label{PAP Remark}
    If $(\G,\lambda)$ has Power's averaging property it is not necessarily the case that any given unitary representation $(\G,\pi)$ has Power's averaging property. Indeed, $(\G,\varpi)$ has Power's averaging property if and only if $h = \widehat{\epsilon}$, i.e., $\G$ is trivial.
\end{remark}
For $1\leq p < \infty$, let
$$\pi_{\PF^*_p} : C^*(\G) \to C^*_{\PF^*_p}(\G)$$
be the canonical quotient map. It  is obvious that if $\sigma\prec \pi$ and $(\G,\pi)$ has Power's averaging property then so does $(\G,\sigma)$. As noted in Remark \ref{PAP Remark}, the converse does not always hold.
 \begin{thm}\label{PAP Theorem}
     Let $\G$ be a Kac type DQG. Let $1\leq p <\infty$ and $(\pi,H_\pi)$ be a unitary representation such that $\lambda\prec \pi\prec \pi_{\PF^*_p}$. Then $(\G,\pi)$ has Powers' averaging property if and only if $(\G,\lambda)$ has Powers' averaging property. In particular, $(\G,\pi_{\ell^p})$ has Powers' averaging property if and only if $(\G,\lambda)$ has Powers' averaging property.
 \end{thm}
 \begin{proof}
     Assume $(\G,\lambda)$ has Power's averaging property. We will prove $(\G, \pi_{\PF^*_p})$ has Power's averaging property. Since $\pi\prec \pi_{\PF^*_p}$, we then immediately find that $(\G,\pi)$ has Powers' averaging property.
     
     By Corollary \ref{Quotient Maps of PFunctions}, $C^*_{\PF^*_2}(\G)\cong C^*_r(\G)$. Furthermore, $\PF^*_p(\G)\cong \PF^*_q(\G)$ where $q$ is the Holder conjugate of $p$. So, we assume $2 < p$. Fix $a\in \C[\G]\cap \ker(h)$ and let $(f_\alpha)\subseteq \Prob(\G)$ be a net such that $\|\lambda(a\star f_\alpha)\|\to 0$. Thanks to Proposition \ref{SpectralInterpolation},
     $$\|\pi_{\PF^*_p}(a \star f)\| \leq \|\lambda(a\star f)\|^{1-\theta} \|\pi_{\PF^*_{p'}}(a\star f)\|^\theta$$
     where $p' > p$, $\frac{1}{p}  = \frac{1-\theta}{2} + \frac{\theta}{p'}$, and $f\in \Prob(\G)$. Since $\|\pi_{\PF^*_p}(a\star f)\|\leq \|\pi_{\PF^*_p}(a)\|$ for every $f\in \Prob(\G)$, there exists $M > 0$ such that $\sup_{f\in \Prob(\G)}\|\pi_{\PF^*_p}(a\star f)\|^\theta \leq M$. Therefore,
     $$\|\pi_{\PF^*_p}(a \star f_\alpha)\|\leq M \|\lambda(a\star f_\alpha)\|^{1-\theta} \to 0.$$
     The converse is obvious.

     The claim concerning $\ell^p$-$C^*$-algebras follows immediately from the above and Lemma~\ref{PFp to lp Quotients}.
 \end{proof}
 \begin{cor}\label{PAP: Examples}
    Let $\G$ be a unimodular DQG of the form $\F O_F$ or $\F U_F$. Then $(\G, \pi_{\ell^p})$ has Powers' averaging property for every $1\leq p < \infty$. In particular, the $C^*$-algebras $C^*_{\ell^p}(\G)$ have a unique trace and have $\ker_{\pi_{\ell^p}}(\lambda)$ as a unique maximal ideal.
 \end{cor}
 \begin{proof}
    First, we will note that $(\F O_F, \lambda)$ has Powers' averaging property using the work in \cite{VV07}. It was observed in \cite{AndersonS, Ban97} that $(\F U_F,\lambda)$ has Powers' averaging property. Then, to complete the proof, apply Theorem~\ref{PAP Theorem}. The maximal ideal and unique trace properties are due to Proposition~\ref{PAP and Max Ideals}.

    Let $V\in C^*_r(\F O_F)\otimes B(H)$ be the fundamental representation of $O_F^+$. As in \cite{VV07}, let $U = \sigma(V)$ and for $a\in C^*_r(\F O_F)$ we let
    \begin{align*}
        \tilde{P}(a) &=\frac{1}{2N}( (\mathrm{tr}\otimes\id)(U^*(1\otimes a)U) +  (\mathrm{tr}\otimes\id)(U(1\otimes a)U^*))\\
        &= \frac{1}{2N}((\mathrm{tr}+\mathrm{tr}\circ S)\otimes\id)(W^*(1\otimes a)W) = a\star f_U.
    \end{align*}
    where $f_U = \frac{1}{2N}(\mathrm{tr}+\mathrm{tr}\circ S)$ and we remark that since $\F O_F$ is Kac type, $Q = 1$. For each integer $k\geq 1$, $\tilde{P}^k(a) = a\star f_U^{\star k}$. In the proof of \cite[Theorem 7.2]{VV07} it was shown that $\|a\star f_U^{\star k}\| = \|\tilde{P}^k(a)\| \to^{k\to\infty} h(a)$ for every $a\in C^*_r(\F O_F)$, which completes the proof.
 \end{proof}
 In the case where $\G = G$ is a discrete group, we obtain a new characterization of simplicity of $C^*_r(G)$. To our knowledge this result is new, even for its application to $G = \F_N$.
\begin{cor}\label{Characterization of C*simplicity}
    Let $\G = G$ be a discrete group. Let $(\pi, H_\pi)$ be a unitary representation such that $\lambda\prec\pi\prec \pi_{\PF^*_p}$ for some $1\leq p < \infty$. The following are equivalent:
    \begin{enumerate}
        \item $(G,\lambda)$ has Powers' averaging property;
        \item $(G,\pi)$ has Powers' averaging property;
        \item $C^*_r(G)$ is simple;
        \item $\ker_\pi(\lambda)\triangleleft C_\pi^*(G)$ is the unique maximal ideal.
    \end{enumerate}
\end{cor}
\begin{proof}
    $(1\iff 2)$ This is a special case of Theorem \ref{PAP Theorem}.

    $(1\iff 3)$ This is the celebrated theorem of Kennedy \cite{Ken20} and Haagerup \cite{Hag17}.

    $(2\implies 4)$  This is a special case of Proposition \ref{PAP and Max Ideals}.

    $(4\implies 3)$ This is obvious.
\end{proof}
\begin{remark}\label{Remark on LPOperator Algebras}
     Let us mention a result in \cite{Phi19} that relates to Corollary~\ref{Characterization of C*simplicity}. There, an analogue of Powers' averaging property was developed for $\ell^p$-operator algebras with the symmetrized $p$-pseudofunctions as a prominent example. As expected, Powers' averaging property implies simplicity of the given algebra (see \cite[Proposition 2.4]{Phi19}). This notion was used to show that if $C^*_r(G)$ is simple then $\PF^*_p(G)$ is simple for all $p\in (1,\infty)$ in \cite[Theorem 2.5]{Phi19}. The rough steps of the proof are the following: as was shown in the proof of \cite[Proposition 2.3]{Phi19}, if $C^*_r(G)$ has Powers' averaging property then $\PF^*_p(G)$ has Powers' averaging property and then the rest is clear. On the other hand, the converse of \cite[Theorem 2.5]{Phi19} remains unknown.
 \end{remark}

\subsection{Unique trace property}
\label{sec:uniquetrace}
In the previous subsection we obtained a criterion, namely Powers' averaging property, for when an $\ell^p$-$C^*$-algebra has the unique trace property. Using this criterion, we showed that the $C^*$-algebras $C^*_{\ell^p}(\F U_N)$ have a unique trace for all $1\leq p < \infty$, resolving a left over problem in \cite{brannancv} (see \cite[Remark 5.24]{brannancv}). In this subsection we characterize the unique trace property for $\ell^p$-$C^*$-algebras.
\begin{thm}\label{IdempotentStateLp}
    Let $\G$ be a Kac type discrete quantum group and let $\widehat{\qH}$ be a compact quasi-subgroup of $\widehat{\G}$ with associated idempotent state $\omega \in P(\G)$. We have that $\widehat{\qH}\backslash\widehat{\G}$ is coamenable if and only if $\omega\in P_{\ell^p}(\G)$ for any $1\leq p < \infty$.
\end{thm}
\begin{proof}
    Suppose that $\widehat{\qH}\backslash\widehat{\G}$ is coamenable. Then $\omega\in P_r(\G)\subseteq P_{\ell^p}(\G)$ for any $1\leq p < \infty$. Conversely, suppose that $\omega\in P_{\ell^p}(\G)$. It is easily checked that $\omega|_{\C[\fH]} = \widehat\epsilon|_{\C[\fH]} = \widehat\epsilon_{\fH}$. In other words, $\omega|_{C^*_{\ell^p}(\fH)}\in P_{\ell^p}(\fH)$ is a continuous extension of the counit and by Theorem~\ref{Lp Reps of H} 2., we conclude that $\widehat{\fH}$ is coamenable. Then $\widehat{\qH}\backslash\widehat{\G}$ is coamenable by \cite[Corollary 6.6]{DeR26}.
\end{proof}
Recall that $\widehat{\qH}\leq\widehat{\G}$ is a closed quantum subgroup if there exists a unital, surjective $*$-homomorphism $q_{\qH} : C^*(\G)\to C^*(\qH)$ such that $(q_{\qH}\otimes q_{\qH})\circ\widehat\Delta_{\G} = \widehat\Delta_{\qH}\circ q_{\qH}$. We have that $\widehat{\qH}$ is, in particular, a compact quasi-subgroup of $\widehat{\G}$ with idempotent state $\omega = h_{\widehat{\qH}}\circ q_\qH$.
\begin{thm}\label{UTPKacDQGs}
    Let $\G$ be a Kac type discrete quantum group and let $1\leq p < \infty$. We have that $C^*_r(\G)$ has a unique trace if and only if $C^*_{\ell^p}(\G)$ has a unique trace.
\end{thm}
\begin{proof}
    If $C^*_{\ell^p}(\G)$ has a unique trace, then $C^*_r(\G)$ has a unique trace because $P_r(\G)\subseteq P_{\ell^p}(\G)$. Conversely, choose an integer $k\geq p$ and suppose $\tau\in P_{\ell^p}(\G)\subseteq P_{\ell^k}(\G)$ is a tracial state. Let $A = \lambda_{\widehat{\G}}(\tau)$. Let $\pi$, $\mathcal{H}_0$, and $\mathcal{H}$ be defined as in the proof of Theorem \ref{IdempotentStateLp}. Likewise, we find a net of unit vectors $(\xi)_{i\in I}\subseteq \mathcal{H}_0$ such that $\varphi^\pi_{\xi_i,\xi_i}\to^{wk*} A$ in $B_{\ell^k}(\G)$ and hence $\lambda^{-1}((\varphi^\pi_{\xi_i,\xi_i})^k) \to^{wk*} \tau^k\in B_r(\G)$ where, by abuse of notation, $\lambda : C^*_{\ell^k}(\G)\to C^*_r(\G)$ denotes the canonical quotient map. By uniqueness of trace, $\tau^{*k} = h$ and so for $\pi\in \mathrm{Irr}(\widehat{\G})$
    $$\pi(\tau)^k = \pi(h) = \begin{cases} 1 &\text{if} ~ \pi = \mathrm{triv}\\ 0 &\text{otherwise}\end{cases}$$
    where $\mathrm{triv}$ is the trivial representation.
        
    Consider the case where $\tau\circ \widehat{S} = \tau$. For $\pi\in \mathrm{Irr}(\widehat{\G})\setminus \{\mathrm{triv}\}$, it follows from $\widehat{S}$-invariance that $\pi(\tau)^* = \pi(\tau)$. Since $\pi(\tau)^k = 0$, this implies $\pi(\tau) = 0$, and since $\pi$ was an arbitrary non-trivial irreducible representation, $\tau = h$. We have shown that the only $\widehat{S}$-invariant tracial state is $h$.
        
    In general, from the above we obtain $\frac{1}{2}(\tau + \tau\circ \widehat{S}) = h$. For $\pi\in \mathrm{Irr}(\widehat{\G})\setminus \{\mathrm{triv}\}$, this implies $\pi(\tau) = -\pi(\tau)^*$. Since $\pi(\tau)^k = 0$, $\pi(\tau) = 0$, and since $\pi$ was an arbitrary non-trivial irreducible representation, $\tau = h$. 
\end{proof}

\section{Properties of exotic CQG $C^*$-algebras II}
\label{sec:properties2}
In the previous section, we showed that the $\ell^p$-$C^*$-algebras of Kac type discrete quantum groups are quite well-behaved when it comes to the unique trace property and Powers' averaging property. They either all have the unique trace property or Powers' averaging property, or none of them do. Here, we will show that the $\ell^p$-$C^*$-algebras of free unitary and orthogonal discrete quantum groups admit poor structural properties when  $N \ge 3$ and $2 < p < \infty$.

\subsection{Kirchberg's factorization property}
Let $\G$ be a Kac type discrete quantum group. Let $(\sigma_{\lambda,\rho}, \ell^2(\G))$ be the left-right regular representation of $\G\times \G$, which is the unital $*$-representation $\sigma_{\lambda,\rho} : C^*(\G)\otimes_{max} C^*(\G)\to B(\ell^2(\G))$ given by $\sigma_{\lambda,\rho}(a\otimes b) = \lambda(a)\rho(b)$ for $a,b\in C^*(\G)$. We say $\G$ has the {\it (Kirchberg) factorization property} if $\sigma_{\lambda,\rho}$ descends to a unital $*$-representation $C^*(\G)\otimes_{min}C^*(\G)\to B(\ell^2(\G))$ (see \cite{bhattacharyaw}).

Wasserman gave the first example of a non-exact $C^*$-algebra by showing $C^*(\F_N)$ is non-exact for $N\geq 2$ in \cite{wasserman}. A key step of the proof involved showing $\F_N$ has the factorization property. Later, Bhattacharya and Wang showed in \cite{bhattacharyaw} that $\F U_N$ and $\F O_N$ have the factorization property when $N \ne  3$.  (The case $N= 3$ was later implied by the work of Chirvasitu \cite{Ch20}).

\subsection{Useful lemmas}
Before proceeding to our main results, we will record two basic lemmas that we use repeatedly in our aruguments.

\begin{lem}\label{Trivial Rep in LRR Representation}
    The unitary representation $(\sigma_{\lambda,\rho}\circ\widehat{\Delta}, \ell^2(\G))$ contains the trivial representation $(\widehat{\epsilon}, \C)$ as a subrepresentation.
\end{lem}
\begin{proof}
    It is easily checked that $\widehat{\epsilon} = \langle \sigma_{\lambda,\rho}\circ\widehat{\Delta}(\cdot) \Lambda_{\psi_L}(p_0), \Lambda_{\psi_l}(p_0) \rangle$ where $p_0\in \ell^\infty(\G)$ is the support projection of the counit of $\G$.
\end{proof}

\begin{lem}\label{Restriction of Tensored Reps}
    Let $(\pi, H_\pi)$ and $(\sigma, H_\sigma)$ be unitary representations of $\G\times \G$. We have that
    \begin{enumerate}
        \item $(\pi\otop\sigma )|_{C^*(\G)\otimes 1} = \pi|_{C^*(\G)\otimes 1}\otop \sigma|_{C^*(\G)\otimes 1}$, and

        \item $(\pi\otop\sigma )|_{1\otimes C^*(\G)} = \pi|_{1\otimes C^*(\G)}\otop \sigma|_{1\otimes C^*(\G)}$.
    \end{enumerate}
\end{lem}
\begin{proof}
    Recall that the coproduct $\widehat\Delta^u_{\G\times\G} : C^*(\G)\otimes C^*(\G)\to (C^*(\G)\otimes C^*(\G))\otimes (C^*(\G)\otimes C^*(\G))$ is given by
    $$\widehat{\Delta}^u_{\G\times\G}(a) = (\id\otimes\Sigma\otimes\id)(\widehat{\Delta}^u_\G\otimes\widehat{\Delta}^u_\G(a)),~ a\in C^*(\G)\otimes C^*(\G)$$
    where $\Sigma(x\otimes y) = y\otimes x$ is the flip map on $C^*(\G)\otimes C^*(\G)$. Then
    \begin{align*}
        (\pi\otop\sigma)(a\otimes 1) &= (\pi\otimes\sigma)(a_{(1)}\otimes 1\otimes a_{(2)}\otimes 1)
        \\
        &= \pi(a_{(1)}\otimes 1)\otimes \sigma(a_{(2)}\otimes 1) = \pi|_{C^*(\G)\otimes 1}\otop \sigma|_{C^*(\G)\otimes 1}(a\otimes 1)
    \end{align*}
    for $a\in C^*(\G)$, where we are using the Sweedler notation $\widehat{\Delta}^u(a) = a_{(1)}\otimes a_{(2)}$. This establishes condition $1$. Condition $2$ follows similarly.
\end{proof}

\subsection{Failure of the local lifting property}
A unital $C^*$-algebra has the {\it local lifting property (LLP)} if for every finite dimensional operator system $E\subseteq A$, unital $C^*$-algebra with closed two sided ideal $J$, and UCP map $\Psi : A\to B/J$, the map $\Psi|_E$ lifts to a ucp map $A\to B$ in the sense that there exists a UCP map $\tilde{\Psi} : A\to B$ such that $\Psi = q\circ\tilde{\Psi}$ where $q : B\to B/J$ is the quotient map. Kirchberg showed that a $C^*$-algebra $A$ has the LLP if and only if $A\otimes_{min} B(H) = A\otimes_{max}B(H)$ canonically, where $H$ is the separable infinite dimensional Hilbert space (see \cite[Theorem 16.2]{pisier}).

We will prove that the $\ell^p$-$C^*$-algebras of free unitary and orthogonal quantum groups with $N\geq 3$ do not have the LLP. We will use the following result in our proof.
\begin{thm}(Effros-Haagerup \cite[Theorem 3.2]{effrosh})\label{Exactness Theorem of EH}
    Let $B$ be a unital $C^*$-algebra with closed two-sided ideal $J$. If $A = B/J$ admits the LLP then the sequence
    $$0\to J\otimes A \to B\otimes C\to A\otimes C\to 0$$
    is exact for every $C^*$-algebra $C$.
\end{thm}
\begin{thm}\label{Non LLP}
    Suppose $\G$ is a non-amenable Kac type discrete quantum group with the factorization property. Then $C^*_{\ell^p}(\G)$ does not have the LLP for $2\leq p < \infty$. In particular, this result holds for $\F U_N$ and $\F O_N$ when $N\geq 3$.
\end{thm}
\begin{proof}
    Let $J$ be the kernel of the canoncial quotient map $q : C^*(\G)\to C^*_{\ell^p}(\G)$. We will prove that the sequence
    \begin{align}\label{Sequence}
        0\to J\otimes C^*(\G)\to C^*(\G)\otimes C^*(\G)\to C^*_{\ell^p}(\G)\otimes C^*(\G)\to 0
    \end{align}
    is not exact. With some abuse of notation, we will consider $\sigma_{\lambda,\rho}$ as a unital $*$-representation of $C^*(\G)\otimes C^*(\G)$. For a contradiction, suppose sequence \eqref{Sequence} is exact. Note that $\ker\sigma_{\lambda,\rho}\supseteq \ker\lambda\otimes C^*(\G)\supseteq J\otimes C^*(\G)$ since $\ker\sigma_{\lambda,\rho}|_{C^*(\G)\otimes 1} = \ker\lambda$. Therefore, $\sigma_{\lambda,\rho}$ descends to a unital $*$-representation on $C^*_{\ell^p}(\G)\otimes C^*(\G)$. Let $(\pi_{p}, H_p)$ be a unitary representation of $\G$ which extends continuously to $C^*_{\ell^p}(\G)$. Then the unitary representation $(\pi_p\otimes \varpi, H_p\otimes H_\varpi)$ of $\G\times\G$ descends to a unital $*$-representation of $C^*_{\ell^p}(\G)\otimes C^*(\G)$ and so $\sigma_{\lambda,\rho}\prec \pi_p\otimes\varpi$. Now, $(\pi_p\otimes \varpi)\circ\widehat{\Delta} = \pi_p\otop\varpi$ is an $\ell^p$-representation of $\G$ (see \cite[Lemma 3.6]{brannancv}) and $\sigma_{\lambda,\rho}\circ\widehat{\Delta}$ contains $\widehat{\epsilon}$ as a subrepresentation, so $\widehat{\epsilon}$ descends to a unital $*$-representation of $C^*_{\ell^p}(\G)$. This contradicts \cite[Theorem 4.5]{brannancv}. We conclude that $C^*_{\ell^p}(\G)$ does not have the LLP using Theorem~\ref{Exactness Theorem of EH}. The statement about $\F U_N$ and $\F O_N$ follows from the fact they have the factorization property \cite{bhattacharyaw, Ch20} and are non-amenable.
\end{proof}

\subsection{Failure of local reflexivity}
A $C^*$-algebra $A$ is {\it locally reflexive} if for every finite dimensional subspace $E\subseteq A$ and complete contraction $\Psi : E\to A^{**}$ there exists a net $\Psi_i : E\to A$ of complete contractions such that $\Psi_i\to \Psi$ in the point-weak$^*$ topology. Local reflexivity is equivalent to property $C$ (see \cite{archboldb}) and every exact $C^*$-algebra is an example of a locally reflexive $C^*$-algebra.

We will show exotic $\ell^p$-$C^*$-algebras of non-amenable discrete quantum groups with the factorization property are not locally reflexive and hence are not exact. The proof is similar to but more complicated than the proof of Theorem~\ref{Non LLP}. For this result we will require another result of Effros and Haagerup.
\begin{thm}(Effros-Haagerup \cite[Proposition 5.3]{effrosh})\label{Locally Reflexive Theorem of EH}
    Let $A$ be a locally reflexive $C^*$-algebra. Then the sequence
    $$0\to J\otimes C \to A\otimes C\to (A/J)\otimes C\to 0$$
    is exact for every $C^*$-algebra $C$ and closed two-sided ideal $J$ of $A$.
\end{thm}
\begin{thm}\label{Non Locally Reflexive}
    Suppose $\G$ is a non-amenable Kac type discrete quantum group with the factorization property and let $2 < p < \infty$. If $C^*_{\ell^p}(\G)$ is an exotic CQG $C^*$-algebra then it is not locally reflexive. In particular, every $\ell^p$-$C^*$-algebra of $\F U_N$ and $\F O_N$ is not locally reflexive when $N\geq 3$.
\end{thm}
\begin{proof}
    Let $J$ be the kernel of the canoncial quotient map $q : C^*_{\ell^p}(\G)\to C^*_r(\G)$. We will prove that the sequence
    \begin{align}\label{Sequence2}
        0\to J\otimes C^*(\G)\to C^*_{\ell^p}(\G)\otimes C^*(\G)\to C^*_r(\G)\otimes C^*(\G)\to 0
    \end{align}
    is not exact. Let $(\pi, H_\pi)$ be a faithful unitary $\ell^p(\G)$-representation which extends continuously to $C^*_{\ell^p}(\G)$. We will consider the representation $\sigma := (\pi\otimes\widehat{\epsilon})\otop \sigma_{\lambda,\rho}$ of $\G\times\G$.
    
    Note that the factorization property implies that $\sigma_{\lambda,\rho}\prec \varpi\otimes\varpi$. Then
    $$\sigma\prec (\pi\otimes\widehat{\epsilon})\otop (\varpi\otimes\varpi) = (\pi\otimes\varpi)\otop \varpi \prec \pi\otimes\varpi$$
    since $\pi\otop\varpi$ is an $\ell^p(\G)$-representation. Equivalently, $\sigma_{\lambda,\rho}$ descends to a continuous $*$-representation of $C^*_{\ell^p}(\G)\otimes C^*(\G)$.

    Next, $\sigma|_{C^*(\G)\otimes 1} = \pi\otop\lambda$ is unitarily equivalent to an amplification of $\lambda$ by Fell's absorption principle. So, $\ker\sigma\supseteq J\otimes C^*(\G)$. If \eqref{Sequence2} were exact, we would have that $\sigma$ descends to a $*$-representation of $C^*_r(\G)\otimes C^*(\G)$. We will prove that this is not the case.

    Let $a\in C^*(\G)$. Then
    \begin{align*}
        \sigma(\widehat{\Delta}^u(a)) &= (\pi\otimes\widehat{\epsilon}\otimes \sigma_{\lambda,\rho})(\id\otimes\Sigma\otimes\id)((\id\otimes\id\otimes\widehat{\Delta}^u)(\id\otimes\widehat{\Delta}^u)(\widehat{\Delta}^u(a)))
        \\
        &= \pi(a_{(1)})\otimes \sigma_{\lambda,\rho}((\id\otimes (\widehat{\epsilon\otimes\id})\circ\widehat{\Delta}^u)(\widehat{\Delta}^u(a_{(2)})))
        \\
        &= \pi(a_{(1)})\otimes \sigma_{\lambda,\rho}(\widehat{\Delta}^u(a_{(2)}))
        \\
        &= (\pi\otop (\sigma_{\lambda,\rho}\circ\widehat{\Delta}^u))(a)
    \end{align*}
    where, again, we are using the Sweedler notation $\widehat{\Delta}^u(a) = a_{(1)}\otimes a_{(2)}$. From this we have that $\sigma\circ\widehat{\Delta}^u$ contains $\pi$ as a subrepresentation because $\sigma_{\lambda,\rho}\circ\widehat{\Delta}^u$ contains $\widehat{\epsilon}$ as a subrepresentation. Also, $\lambda\otop \varpi = (\lambda\otimes\varpi)\circ\widehat{\Delta}^u$ is unitarily equivalent to an amplification of $\lambda$ by Fell's absorption principle which means that $\sigma$ is not weakly contained in $\lambda\otop\varpi$ because $\pi$ is not weakly contained in $\lambda$ by assumption. So, sequence \eqref{Sequence2} cannot be exact and the result follows from Theorem~\ref{Locally Reflexive Theorem of EH}. The statement about $\F U_N$ and $\F O_N$ follows from the fact they have the factorization property, are non-amenable, and as well since every one of their $\ell^p$-$C^*$-algebras with $2 < p < \infty$ is exotic \cite[Theorem 5.4 and Corollary 5.23]{brannancv}.
\end{proof}

\subsection{Amenable traces}
Let $A\subseteq B(H)$ be a unital $C^*$-algebra. A tracial state $\tau : A\to \C$ is {\it amenable} if there exists a state $\tilde{\tau} : B(H)\to \C$ such that $\tilde{\tau}|_A = \tau$ and $\tilde{\tau}(u^*Tu) = \tilde{\tau}(T)$ for every $T\in B(H)$ and unitary $u\in A$. This definition is independent of the embedding $A\subseteq B(H)$. Equivalently, $\tau$ is amenable if and only if the functional $A\otimes_{alg}A^{op}\to\C$, $a\otimes b^{op}\mapsto \tau(ab)$ is continuous with respect to the minimal $C^*$-tensor norm (see \cite[Theorem 3.1.6]{brown}). Here we will show that certain exotic CQG $C^*$-algebras of the form $C^*_D(\G)$, where $D$ is an ideal of $C^*(\G)$, do not admit amenable traces. Note that such examples include the case where $D = \ell^p(\G)$, $1< p < \infty$ and $\G$ is non-amenable. We then use this result to prove further structural failures of such CQG $C^*$-algebras.

Note that since $\ell^\infty(\G)$ is a bounded direct sum of matrix algebras, any algebraic ideal of $\ell^\infty(\G)$ is self-adjoint. Recall that the condition $c_c(\G)\subseteq D$ below ensures that $C^*_D(\G)$ is a CQG $C^*$-algebra of $\G$.
\begin{thm}\label{Non-amenable-trace}
    Let $\G$ be a Kac type discrete quantum group and $c_c(\G)\subseteq D$ an algebraic ideal of $\ell^\infty(\G)$. If the counit does not continuously extend to $C^*_D(\G)$ then $C^*_D(\G)$ does not admit an amenable trace.
\end{thm}
\begin{proof}
    Suppose that $C^*_D(\G)$ admits an amenable trace $\tau$. Then $a\otimes b^{op}\mapsto \tau(ab)$ extends to a state on $C^*_D(\G)\otimes C^*_D(\G)^{op}$. Observe that if $\pi$ is a $D$-representation of $\G$, then so is $\overline{\pi}$ since $D$ is self-adjoint. Therefore $C^*_D(\G)\cong C^*_D(\G)^{op}$ via $a^{op}\mapsto \widehat{S}(a)$ since
    \begin{align*}
        \|\widehat{S}(a)\|_{C^*_D(\G)} &= \sup\{ \|\pi(\widehat{S}(a))\| : \text{$\pi$ is a $D$-representation} \}
        \\
        &=\sup\{ \|\overline{\pi}(\widehat{S}(a))\| : \text{$\pi$ is a $D$-representation}\}
        \\
        &=\sup\{ \|\pi(a)\| : \text{$\pi$ is a $D$-representation}\} \\
        &=\|a\|_{C^*_D(\G)}
    \end{align*}
    for $a\in \C[\G]$. Therefore $\tau\circ m\circ (\id\otimes \widehat{S})$ extends to a state on $C^*_D(\G)\otimes C^*_D(\G)$, where $m$ denotes the multiplication map. In particular, $\tau\circ m\circ (\id\otimes \widehat{S})\circ\widehat{\Delta}^D = \widehat{\epsilon}$ is a state on $C^*_D(\G)$, which contradicts our assumption of $C^*_D(\G)$.
\end{proof}
A $C^*$-algebra $A$ has the {\it weak expectation propety (WEP)} if for every faithful representation $\pi : A\to B(H)$ there exists a UCP map $\Psi : B(H)\to A''$ such that $\Psi(\pi(a)) = \pi(a)$ for every $a\in A$. We say $A$ is {\it quasi-diagonal} if there exists a net of UCP maps $\Phi_i : A\to M_{n_i}(\C)$ such that $\|\Phi_i(a)\Phi_i(b) - \Phi_i(ab)\|\to 0$ and $\|\Phi_i(a)\|\to \|a\|$ for all $a, b\in A$.

\begin{cor}
    Let $\G$ be a Kac type discrete quantum group. Suppose that $c_c(\G)\subseteq D$ is algebraic ideal of $\ell^\infty(\G)$ such that the counit does not extend continuously to $C^*_D(\G)$. Then
    \begin{enumerate}
        \item $C^*_D(\G)$ is not quasi-diagonal;
        \item $C^*_D(\G)$ does not have the WEP.
    \end{enumerate}
\end{cor}
\begin{proof}
    Condition $1$ follows from the fact that every quasi-diagonal $C^*$-algebra admits an amenable trace (see \cite[Proposition 7.1.16]{browno}). Condition $2$ follows from the fact that every tracial state on a $C^*$-algebra with the WEP is amenable (see \cite[Proposition 4.2.2]{brown}) and $C^*_D(\G)$ admits the Haar state as a trace.
\end{proof}

\subsection{Tensor products}
Examples of $C^*$-algebras $A$ and $B$ where $A\otimes_{alg}B$ admits a continuum of $C^*$-norms have featured in the literature over the last decade (see \cite{ozawap} and \cite{wiersma}). Here we will produce a class of examples where $A$ and $B$ are $\ell^p$-$C^*$-algebras of certain Kac type discrete quantum groups.
\begin{thm}\label{Tensor Product Norms}
    Suppose that $\G$ is a non-amenable Kac type discrete quantum group with the IHAP. If $(\pi, H_\pi)$ is a unitary representation of $\G$ that weakly contains $\lambda$ and $2\leq p < \infty$ then $C^*_\pi(\G)\otimes_{alg}C^*_{\ell^p}(\G)$ admits $2^{\chi_0}$ many $C^*$-norms.
\end{thm}
\begin{proof}
    For each $1\leq q < \infty$, let $(\pi_q, H_q)$ be an $\ell^q(\G)$-representation that extends continuously to a faithful $*$-representation of $C^*_{\ell^q}(\G)$. We will consider the representation $\sigma_q := (\pi_q\otimes \widehat{\epsilon})\otop\sigma_{\lambda, \rho}$ of $\G\times\G$, where $q\geq p$.

    Observe that $\sigma_q|_{1\otimes C^*_{\ell^p}(\G)} = \rho$ is an $\ell^q(\G)$-representation and $\sigma_q|_{C^*_\pi(\G)\otimes 1} = \pi_q\otop\lambda$ is unitarily equivalent to an amplification of $\lambda$. Since $\pi$ is weakly contianed in $\lambda$, we thus have that $\sigma_q$ descends to a $*$-representation of $C^*_\pi(\G)\otimes_{alg}C^*_{\ell^p}(\G)$. Therefore $\sigma_q\oplus (\pi\otimes \pi_p)$ descends to a $*$-representation of $C^*_\pi(\G)\otimes_{alg}C^*_{\ell^q}(\G)$ for every $q > p$. We will produce a continuum of non-weakly equivalent representations of the form $\sigma_q$.

    As in the proof of Theorem~\ref{Non Locally Reflexive}, we can show that $\sigma_q\circ\widehat{\Delta}^u = \pi_q\otop (\sigma_{\lambda,\rho}\circ\widehat{\Delta}^u)$. As $\pi_q\otop (\sigma_{\lambda,\rho}\circ\widehat{\Delta}^u)$ is an $\ell^q(\G)$-representation and $\sigma_{\lambda,\rho}\circ\widehat{\Delta}^u$ contains $\widehat{\epsilon}$ as a subrepresentation, we conclude that $\sigma_q\circ\widehat{\Delta}^u$ is weakly equivalent to $\pi_q$. Furthermore, $\pi\otop \pi_q$ is an $\ell^q(\G)$-representation. So, $\sigma_q\oplus (\pi\otimes \pi_p)$ is weakly equivalent to $\pi_q$ for every $q > p$. It follows from Proposition~\ref{Continuity of Norms} and Corollary~\ref{Exotic CQH C*algebras} that there exists a subset $A\subseteq (p, \infty) $ of cardinality $2^{\chi_0}$ such that for every $q,q'\in A$ with $q \neq q'$ we have that $\pi_{q'}$ weakly contains $\pi_q$ but are non-weakly equivalent. The corresponding representations $\sigma_q\oplus (\pi\otimes \pi_p)$ are hence pairwise non-weakly equivalent for $q\in A$. Hence $C^*_\pi(\G)\otimes_{alg}C^*_{\ell^p}(\G)$ admits a continuum of $C^*$-norms.
\end{proof}
As a consequence, we have the following.
\begin{cor}\label{Tensor product corollary}
    Suppose that $\G$ is a non-amenable Kac type discrete quantum group with the IHAP. Then $C^*_r(\G)\otimes_{alg}C^*_r(\G)$ and $C^*_r(\G)\otimes_{alg} C^*(\G)$ each admit $2^{\chi_0}$ many $C^*$-norms.
\end{cor}

\end{document}